\pdfoutput=1
\documentclass[11pt]{amsart}
\usepackage[a4paper,hmargin=3.1cm,vmargin=3.1cm]{geometry}
\usepackage{amsmath,amssymb,amsthm,mathrsfs}
\usepackage{enumitem}
\usepackage{booktabs,array}
\usepackage{microtype}
\usepackage{tikz}
\usetikzlibrary{patterns,decorations.pathreplacing,arrows.meta}
\usepackage[colorlinks=true,linkcolor=blue!50!black,citecolor=blue!50!black,urlcolor=blue!50!black]{hyperref}
\hypersetup{pdftitle={Double variational principle for dynamical dimension}}

\definecolor{c1}{HTML}{2166AC}
\definecolor{c2}{HTML}{E08214}
\definecolor{c3}{HTML}{1B9E77}
\definecolor{c4}{HTML}{D6604D}
\definecolor{c5}{HTML}{E7298A}
\definecolor{c6}{HTML}{7F7F7F}

\newtheorem{maintheorem}{Theorem}

\newtheorem{maincorollary}[maintheorem]{Corollary}
\newtheorem{theorem}{Theorem}[section]
\newtheorem{lemma}[theorem]{Lemma}
\newtheorem{claim}[theorem]{Claim}
\newtheorem{proposition}[theorem]{Proposition}
\newtheorem{corollary}[theorem]{Corollary}
\theoremstyle{definition}
\newtheorem{definition}[theorem]{Definition}
\newtheorem{example}[theorem]{Example}

\theoremstyle{remark}
\newtheorem{remark}[theorem]{Remark}
\numberwithin{equation}{section}

\newcommand{\Z}{\mathbb{Z}}
\newcommand{\R}{\mathbb{R}}
\newcommand{\Ban}{\mathbb{B}}
\newcommand{\eps}{\varepsilon}
\newcommand{\mdim}{\operatorname{mdim}}
\newcommand{\lmdimM}{\underline{\operatorname{mdim}}_{\mathrm{M}}}
\newcommand{\umdimM}{\overline{\operatorname{mdim}}_{\mathrm{M}}}
\newcommand{\lrdim}{\underline{\operatorname{rdim}}}
\newcommand{\urdim}{\overline{\operatorname{rdim}}}
\newcommand{\ord}{\operatorname{ord}}
\newcommand{\mesh}{\operatorname{mesh}}
\newcommand{\diam}{\operatorname{diam}}
\newcommand{\co}{\operatorname{co}}
\newcommand{\Prob}{\operatorname{Prob}}
\newcommand{\Hom}{\operatorname{Hom}}
\newcommand{\Ver}{\operatorname{Ver}}
\newcommand{\cU}{\mathcal{U}}
\newcommand{\cV}{\mathcal{V}}

\newcommand{\cD}{\mathscr{D}}
\newcommand{\cE}{\mathscr{E}}
\newcommand{\norm}[1]{\lVert #1\rVert}
\newcommand{\ft}{\tilde f}
\newcommand{\id}{\mathrm{id}}

\DeclareTextSymbolDefault{\textsection}{OMS}

\begin{document}

\title{Double variational principle for dynamical dimension}
\author{Yonatan Gutman}
\address{Institute of Mathematics, Polish Academy of Sciences, ul.~\'Sniadeckich 8, 00-656 Warszawa, Poland}
\email{y.gutman@impan.pl}
\author{Gustavo Pessil}
\address{Institute of Mathematics, Polish Academy of Sciences, ul.~\'Sniadeckich 8, 00-656 Warszawa, Poland}
\email{gustavo.pessil@outlook.com}
\author{Xulei Wang}
\address{Institute of Mathematics, Polish Academy of Sciences, ul.~\'Sniadeckich 8, 00-656 Warszawa, Poland}
\email{xl.wang.98@outlook.com}
\date{December 2026}

\begin{abstract}
We prove a double variational principle for every action of a countable group on a compact metrizable space: Meyerovitch's dynamical dimension is the minimum, over compatible metrics, of the supremum of the lower R\'enyi information dimensions of invariant measures. The proof combines a Frostman-type lower bound for information dimensions with a Pontrjagin--Schnirelmann theorem for dynamical box dimensions, which are introduced in this paper. As a consequence, the double variational principle of Lindenstrauss and Tsukamoto for mean dimension holds whenever mean dimension and dynamical dimension coincide, a condition more general than the marker property, and in this case its rate distortion dimensions can be replaced by information dimensions.
\end{abstract}

\maketitle

%=====================================================================
\section{Introduction}\label{sec:intro}

Throughout, a \emph{topological dynamical system} (TDS) is a pair $(X,\Gamma)$ consisting of a compact metrizable space $X$ and an action of a countable discrete group $\Gamma$ on $X$ by homeomorphisms, and $\Prob(X,\Gamma)$ denotes the set of $\Gamma$-invariant Borel probability measures on $X$. If $\Gamma=\Z$, the action is generated by a homeomorphism $T\colon X\to X$, and we write $(X,T)$ and $\Prob(X,T)$ instead. We use mean dimension, metric mean dimension, rate distortion dimensions and the marker property only for such $\Z$-actions. For simplicity, all logarithms are taken to base $2$.

\subsection{Mean dimension and the marker property}
The covering dimension $\dim X$ of a compact metrizable space $X$ counts the number of parameters needed to describe the points of $X$. Two classical theorems relate it to embeddings of $X$ into cubes and to the metric structure of $X$. The Menger--N\"obeling theorem states that if $\dim X<n/2$, then the embeddings $X\to[0,1]^n$ form a dense $G_\delta$ subset of $C(X,[0,1]^n)$~\cite[Chapter~V]{HW}. The theorem of Pontrjagin and Schnirelmann~\cite{PS} states that $\dim X$ is the infimum of the box dimensions of $(X,d)$ over the compatible metrics $d$ on $X$.

Mean dimension theory, initiated by Gromov~\cite{G} and developed by Lindenstrauss and Weiss~\cite{LW}, has sought analogues of these theorems for TDS. The mean dimension $\mdim(X,T)$ counts the number of parameters per unit of time needed to describe the orbits of $(X,T)$ (\S\ref{sec:dim}). It is equal to $n$ for the shift $\sigma$ on the \emph{cubical shift} $([0,1]^n)^\Z$, so it obstructs embeddings into $(([0,1]^n)^\Z,\sigma)$, and Lindenstrauss and Weiss used it to show that not every minimal $\Z$-action embeds into $([0,1]^\Z,\sigma)$, answering a question of Auslander~\cite{LW}. In~\cite{L}, Lindenstrauss proposed three directions for the theory, and he established each of them for extensions of aperiodic minimal $\Z$-actions.

\emph{Embeddings.} Lindenstrauss proved that such $\Z$-actions with $\mdim(X,T)<n/36$ embed into $(([0,1]^n)^\Z,\sigma)$~\cite[Theorem~5.1]{L}. The constant was improved to its optimal value $1/2$~\cite{LTe} by Gutman and Tsukamoto for minimal $\Z$-actions~\cite{GT}, and by Gutman, Qiao and Tsukamoto for $\Z^k$-actions with the \emph{marker property}~\cite{GQT}, a uniform version of aperiodicity (\S\ref{sec:intrommd}).

\emph{Zero dimension and inverse limits of finite entropy.} The small boundary property is the dynamical analogue of being totally disconnected: it asks for a basis of open sets whose boundaries are null, rather than empty, for every invariant measure. It implies $\mdim(X,T)=0$~\cite{LW}, and so does being an inverse limit of finite entropy systems~\cite[Proposition~6.11]{L}. Lindenstrauss proved that, for extensions of aperiodic minimal $\Z$-actions, both conditions are equivalent to $\mdim(X,T)=0$~\cite[Theorem~6.2 and Proposition~6.14]{L}, and Gutman, Lindenstrauss and Tsukamoto extended this to $\Z^k$-actions with the marker property~\cite[Theorem~1.3 and Corollary~5.4]{GLT}. They conjectured that zero mean dimension is equivalent to being an inverse limit of finite entropy systems for all actions of countable amenable groups~\cite[Conjecture~1.1]{GLT}, which is open even for $\Z$-actions.

\emph{Metrics and double variational principle.} The role of box dimension is played by the metric mean dimensions of Lindenstrauss and Weiss, which are bounded below by mean dimension~\cite[Theorem~4.2]{LW}. The analogue of the Pontrjagin--Schnirelmann theorem is the existence of a compatible metric whose metric mean dimensions are equal to the mean dimension. For the lower metric mean dimension, it was proved by Lindenstrauss for extensions of aperiodic minimal $\Z$-actions~\cite[Theorem~4.3]{L} and by Gutman for $\Z$-actions with the marker property~\cite[Appendix~B]{Gu}, and for both metric mean dimensions by Lindenstrauss and Tsukamoto for $\Z$-actions with the marker property~\cite[Theorem~3.12]{LT}. Lindenstrauss and Tsukamoto used this Pontrjagin--Schnirelmann theorem to prove their double variational principle for $\Z$-actions with the marker property~\cite[Theorem~1.1]{LT}:
\[
\mdim(X,T)=\min_d\sup_{\mu\in\Prob(X,T)}\urdim(X,T,d,\mu)=\min_d\sup_{\mu\in\Prob(X,T)}\lrdim(X,T,d,\mu),
\]
where $d$ ranges over all compatible metrics on $X$, and $\lrdim(X,T,d,\mu)\le\urdim(X,T,d,\mu)$ are the rate distortion dimensions of $\mu$ (\S\ref{sec:intrommd}). The Pontrjagin--Schnirelmann theorem is the only step of their proof that requires the marker property~\cite[\S1.3]{LT}.

Without the marker property, the situation is different. Periodic points obstruct embeddings in a way that mean dimension does not detect: $\mdim(X,\id_X)=0$, whereas $(X,\id_X)$ embeds into $(([0,1]^n)^\Z,\sigma)$ if and only if $X$ embeds into $[0,1]^n$. Lindenstrauss and Tsukamoto conjectured that $(X,T)$ embeds into $(([0,1]^n)^\Z,\sigma)$ whenever $\mdim(X,T)<n/2$ and $\dim\operatorname{Fix}(T^k)/k<n/2$ for all $k\ge1$, where $\operatorname{Fix}(T^k)$ is the set of fixed points of $T^k$~\cite[Conjecture~1.2]{LTe}. Dranishnikov and Levin disproved this conjecture~\cite{DL}: they constructed a free $\Z$-action by isometries on a compact metric space, of mean dimension $0$, that embeds into no cubical shift. On the metric side, Lindenstrauss and Tsukamoto asked whether every $\Z$-action admits a compatible metric whose upper metric mean dimension is equal to its mean dimension~\cite[Problem~1.6]{LT}.

\subsection{Meyerovitch's dimension}\label{sec:intromeyer}
Meyerovitch~\cite{Me} introduced a different invariant, the \emph{dynamical dimension} $\dim(X,\Gamma)$ (Definition~\ref{def:dim}; it is denoted $\operatorname{Ddim}$ in~\cite{Sh}). The covering dimension of $X$ is
\[
\dim X=\sup_\cU\ \min_{\cV\succeq\cU}\ \max_{x\in X}\ord(\cV,x),
\]
where $\cU$ ranges over the finite open covers of $X$, $\cV$ over those refining $\cU$, and $\ord(\cV,x)+1$ is the number of members of $\cV$ that contain $x$. Dynamical dimension replaces the maximum over points by a supremum of averages,
\[
\dim(X,\Gamma)=\sup_\cU\ \inf_{\cV\succeq\cU}\ \sup_{\mu\in\Prob(X,\Gamma)}\int_X\ord(\cV,x)\,d\mu(x),
\]
so that $\dim(X,\id_X)=\dim X$. Meyerovitch proved that $\mdim\le\dim$ for actions of countable amenable groups, with equality for actions with the uniform Rokhlin property, in particular for $\Z^k$-actions with the marker property~\cite[Theorems~9.1 and~9.2]{Me}.

We believe that the dimension theory of dynamical systems, developed so far as mean dimension theory, should be based on Meyerovitch's dimension, and its notions should be formulated by Meyerovitch's approach. In this approach, a classical invariant of $X$ is written as an optimization over the set $\Prob(X)$ of Borel probability measures on $X$, and the measures are then restricted to $\Prob(X,\Gamma)$. The averaging is thus over invariant measures at a single instant, rather than over windows of time, and periodic points remain visible. The resulting theory contains classical dimension theory as the case $T=\id_X$, in which $\Prob(X,T)=\Prob(X)$, whereas mean dimension and metric mean dimension vanish for $T=\id_X$. Lindenstrauss's three directions support this view: for dynamical dimension, each of them holds without the marker property.

\emph{Embeddings.} Like mean dimension, dynamical dimension obstructs embeddings into cubical shifts~\cite{Me}, and unlike mean dimension, it is infinite for the example of Dranishnikov and Levin~\cite[Corollary~10.2]{Me}. Shi~\cite{Sh2} proved the corresponding embedding theorem: if $\dim(X,T)<n/2$, then the maps $f\in C(X,[0,1]^n)$ for which $x\mapsto(f(T^mx))_{m\in\Z}$ is an embedding of $(X,T)$ into $(([0,1]^n)^\Z,\sigma)$ form a dense $G_\delta$ subset of $C(X,[0,1]^n)$. The constant $1/2$ and the strict inequality are optimal~\cite[\S8]{Sh2}. For $T=\id_X$, Shi's theorem is the Menger--N\"obeling theorem, and since $\mdim=\dim$ under the marker property, it contains the embedding theorems of~\cite{GT} and, for $\Z$-actions, of~\cite{GQT}.

\emph{Zero dimension and inverse limits of finite entropy.} Meyerovitch proved that, for every TDS, the small boundary property is equivalent to zero dynamical dimension~\cite[Theorem~5.1]{Me}. For $T=\id_X$, this is the classical fact that $X$ has a basis of clopen sets if and only if $\dim X=0$. Under the marker property, where $\mdim=\dim$, it contains Lindenstrauss's equivalence~\cite[Theorem~6.2]{L}. In particular, by~\cite[Corollary~5.2]{GLT}, every $\Z^k$-action of zero dynamical dimension is an inverse limit of finite entropy systems.

\emph{Metrics and double variational principle.} In this paper we develop the metric side of this program, and we prove a double variational principle for dynamical dimension (Theorem~\ref{thm:dvp}): the dynamical dimension of every TDS is the minimum, over compatible metrics, of the supremum of the R\'enyi information dimensions of its invariant measures. This is the analogue of the double variational principle of Lindenstrauss and Tsukamoto~\cite[Theorem~1.1]{LT}, which expresses mean dimension through the rate distortion dimensions of invariant measures under the marker property. Our principle holds for every TDS, that is, for actions of arbitrary countable groups, amenable or not, and more generally for topological-measure pairs, as in~\cite[\S3]{Me} (Theorem~\ref{thm:dvppairs}). It combines a lower bound for information dimensions (Theorem~\ref{thm:infodim}) with a Pontrjagin--Schnirelmann theorem for dynamical box dimensions, which are obtained from box dimension by Meyerovitch's approach (Theorem~\ref{thm:real}). As a consequence, the double variational principle of Lindenstrauss and Tsukamoto holds whenever mean dimension and dynamical dimension coincide, without assuming the marker property, and in this case the rate distortion dimensions in it, which are dynamical, can be replaced by information dimensions, which are static (\S\ref{sec:intrommd}).

\subsection{Main results}\label{sec:introdvp}
Let $d$ be a compatible metric on $X$. For $A\subset X$ let $\diam_dA:=\sup_{x,y\in A}d(x,y)$, and for a finite family $\alpha$ of subsets of $X$ let $\mesh(\alpha,d):=\max_{A\in\alpha}\diam_dA$. For $B\subset X$ and $\eps>0$ let $N(B,d,\eps)$ be the least number of sets of $d$-diameter less than $\eps$ that cover $B$. The lower and upper box dimensions of $(X,d)$ are the $\liminf$ and the $\limsup$ of $\log N(X,d,\eps)/\log(1/\eps)$ as $\eps\to0$. A \emph{partition} of $X$ is a finite partition of $X$ into nonempty Borel sets, and for a partition $\xi$ and $x\in X$ we denote by $\xi(x)$ the member of $\xi$ that contains $x$. We call $\xi$ \emph{$(d,\eps)$-fine} if $\mesh(\xi,d)<\eps$, that is, if its members have $d$-diameter less than $\eps$. Let $\Prob(X)$ be the set of Borel probability measures on $X$, and for $\mu\in\Prob(X)$ let $H_\mu(\xi):=-\sum_{A\in\xi}\mu(A)\log\mu(A)$ be the entropy of $\xi$, with $0\log0=0$.

For $\mu\in\Prob(X)$ and $\eps>0$ let
\[
H_\mu(d,\eps):=\inf_{\mesh(\zeta,d)<\eps}H_\mu(\zeta)
\]
be the $\eps$-entropy of $\mu$. The lower and upper \emph{information dimensions} of $\mu$, in the sense of R\'enyi~\cite{Re}, are
\[
\underline{\dim}_{\mathrm R}(X,d,\mu):=\liminf_{\eps\to0}\frac{H_\mu(d,\eps)}{\log(1/\eps)},\qquad
\overline{\dim}_{\mathrm R}(X,d,\mu):=\limsup_{\eps\to0}\frac{H_\mu(d,\eps)}{\log(1/\eps)}.
\]
For a point distributed according to $\mu$, the entropy $H_\mu(\zeta)$ is the cost of naming the member of $\zeta$ that contains it, that is, of describing the point at precision $\eps$. So the information dimensions measure the cost of describing a single point at high precision, and they depend only on $\mu$ and $d$. Our main result shows that, after optimizing over the metric, the information dimensions of the invariant measures determine dynamical dimension.

\begin{maintheorem}[Double variational principle for dynamical dimension]\label{thm:dvp}
For every TDS $(X,\Gamma)$,
\[
\dim(X,\Gamma)=\min_d\sup_{\mu\in\Prob(X,\Gamma)}\underline{\dim}_{\mathrm R}(X,d,\mu)=\min_d\sup_{\mu\in\Prob(X,\Gamma)}\overline{\dim}_{\mathrm R}(X,d,\mu),
\]
where $d$ ranges over all compatible metrics on $X$.
\end{maintheorem}

For $T=\id_X$, Theorem~\ref{thm:dvp} is the formula $\dim X=\min_d\sup_{\mu\in\Prob(X)}\underline{\dim}_{\mathrm R}(X,d,\mu)$, which classically follows from the theorem of Pontrjagin and Schnirelmann, Szpilrajn's inequality $\dim X\le\dim_{\mathrm H}(X,d)$ and Frostman's lemma~\cite{PS,Sz,HW,Ho}. Theorem~\ref{thm:dvp} is the analogue of the double variational principle of Lindenstrauss and Tsukamoto for mean dimension~\cite[Theorem~1.1]{LT}, which they asked to extend to all $\Z$-actions~\cite[Problem~1.5]{LT}. If $\Prob(X,\Gamma)=\emptyset$, which may happen for nonamenable $\Gamma$, all quantities in Theorem~\ref{thm:dvp} are $-\infty$, with the conventions $\dim(X,\emptyset):=-\infty$~\cite{Me} and $\sup\emptyset:=-\infty$.

\emph{Topological-measure pairs.} The dynamics enters Theorem~\ref{thm:dvp} only through the set $\Prob(X,\Gamma)$, and the theorem is a special case of a result in the setting of topological-measure pairs (see~\cite[\S3]{Me} and~\cite{EN}). A \emph{topological-measure pair} (TMP) $(X,P)$ consists of a compact metrizable space $X$ and a closed convex set $P\subset\Prob(X)$, and its dimension $\dim(X,P)$ is given by Definition~\ref{def:dim}. For a TDS $(X,\Gamma)$, the set $\Prob(X,\Gamma)$ is closed and convex, and $\dim(X,\Prob(X,\Gamma))$ is the dynamical dimension $\dim(X,\Gamma)$~\cite[\S4]{Me}.

\begin{maintheorem}[Double variational principle for topological-measure pairs]\label{thm:dvppairs}
Let $(X,P)$ be a TMP with $P\ne\emptyset$. Then
\[
\dim(X,P)=\min_d\sup_{\mu\in P}\underline{\dim}_{\mathrm R}(X,d,\mu)=\min_d\sup_{\mu\in P}\overline{\dim}_{\mathrm R}(X,d,\mu),
\]
where $d$ ranges over all compatible metrics on $X$.
\end{maintheorem}

Theorem~\ref{thm:dvp} is the case $P=\Prob(X,\Gamma)$ of Theorem~\ref{thm:dvppairs}, apart from the trivial case $\Prob(X,\Gamma)=\emptyset$. Theorem~\ref{thm:dvppairs} also applies, for instance, to the set of common invariant measures of any family of continuous maps $X\to X$, such as a non-invertible map or a semigroup action, which is closed and convex.

Theorem~\ref{thm:dvppairs} follows from two results: a lower bound for information dimensions, and a Pontrjagin--Schnirelmann theorem for dynamical box dimensions.

\begin{maintheorem}\label{thm:infodim}
Let $(X,P)$ be a TMP with $P\ne\emptyset$, and $d$ a compatible metric on $X$. For every cover $\cU$ of $X$ there are $\mu\in P$, $\delta>0$ and $c\ge0$ such that
\[
H_\mu(d,\eps)\ge\dim(\cU,P)\log\frac\delta\eps-c
\]
for every $\eps\in(0,\delta)$. Consequently
\[
\dim(X,P)\le\sup_{\mu\in P}\underline{\dim}_{\mathrm R}(X,d,\mu).
\]%
\end{maintheorem}

In Theorem~\ref{thm:infodim} the measure is chosen before the scale, so the theorem is a version of Frostman's lemma for dynamical dimension. The analogue for mean dimension is the inequality $\mdim(X,T)\le\sup_\mu\lrdim(X,T,d,\mu)$ for rate distortion dimensions~\cite[Corollary~3.13]{LT}, which Lindenstrauss and Tsukamoto derive from a dynamical Frostman lemma for mean Hausdorff dimension~\cite[Theorem~3.11]{LT}.

For the converse inequality we introduce the dynamical box dimensions $\underline{\dim}_{\mathrm B}(X,P,d)\le\overline{\dim}_{\mathrm B}(X,P,d)$ of a TMP $(X,P)$ and a compatible metric $d$ (see Definition~\ref{def:boxdim} in Section~\ref{sec:boxbasics}). They are obtained from box dimension in the way Meyerovitch's dimension is obtained from covering dimension, they bound the information dimensions of the measures in $P$ by~\eqref{eq:infobound}, and they are related to dynamical dimension as box dimensions are related to covering dimension.

For $T=\id_X$, the dynamical box dimensions are the box dimensions of $(X,d)$ (\S\ref{sec:boxbasics}), and their relation to covering dimension is the theorem of Pontrjagin and Schnirelmann~\cite{PS}. They introduced the lower box dimension, under the name metric order, and proved that $\dim X\le\underline{\dim}_{\mathrm B}(X,d)$ for every compatible metric $d$, and that $\dim X$ is the infimum of $\underline{\dim}_{\mathrm B}(X,d)$ over all such $d$. As observed by Lindenstrauss and Tsukamoto, their argument gives a compatible metric $d$ with $\overline{\dim}_{\mathrm B}(X,d)=\dim X$, so that $\dim X$ is the minimum of both the lower and the upper box dimensions~\cite[\S5.1]{LT}. In a now standard formulation, the metrics are pulled back from an infinite-dimensional Banach space by continuous maps, and the size of the set of good maps becomes part of the statement~\cite[\S5.1]{LT}. Theorem~\ref{thm:real} extends this formulation to TMP.

Let $\Ban$ be an infinite-dimensional Banach space with norm $\norm{\cdot}$. The space $C(X,\Ban)$ of continuous maps $X\to\Ban$ is a Banach space with the norm $\norm{f}_\infty:=\sup_{x\in X}\norm{f(x)}$. For $f\in C(X,\Ban)$ let
\[
d_f(x,y):=\norm{f(x)-f(y)}\qquad(x,y\in X),
\]
a continuous pseudometric on $X$, which is a compatible metric if $f$ is injective.

\begin{maintheorem}[Pontrjagin--Schnirelmann theorem for topological-measure pairs]\label{thm:real}
Let $(X,P)$ be a TMP with $P\ne\emptyset$, and $\Ban$ an infinite-dimensional Banach space.
\begin{enumerate}[label=\textup{(\alph*)}]
\item $\dim(X,P)\le\underline{\dim}_{\mathrm B}(X,P,d)$ for every compatible metric $d$ on $X$.
\item The set of injective $f\in C(X,\Ban)$ with $\overline{\dim}_{\mathrm B}(X,P,d_f)\le\dim(X,P)$ is dense in $C(X,\Ban)$.
\item The set of injective $f\in C(X,\Ban)$ with $\underline{\dim}_{\mathrm B}(X,P,d_f)\le\dim(X,P)$ contains a dense $G_\delta$ subset of $C(X,\Ban)$.
\end{enumerate}
Consequently,
\[
\dim(X,P)=\min_d\underline{\dim}_{\mathrm B}(X,P,d)=\min_d\overline{\dim}_{\mathrm B}(X,P,d),
\]
and in particular, for every TDS $(X,\Gamma)$,
\[
\dim(X,\Gamma)=\min_d\underline{\dim}_{\mathrm B}(X,\Gamma,d)=\min_d\overline{\dim}_{\mathrm B}(X,\Gamma,d),
\]%
where $d$ ranges over all compatible metrics on $X$.
\end{maintheorem}

Part~(a) of Theorem~\ref{thm:real} is a consequence of Theorem~\ref{thm:infodim} and~\eqref{eq:infobound}. Parts~(b) and~(c) differ in the size of the set of good maps. A bound for the lower dimension only requires good scales $\eps_j\to0$, and the bound at a single scale is an open condition on $f$, so the Baire category theorem yields a dense $G_\delta$ set. A bound for the upper dimension must hold at all small scales simultaneously, and the single-scale openness argument does not apply to it (Remark~\ref{rem:liminf}). Theorem~\ref{thm:real}(b) is therefore proved by a construction that controls all scales at once, and it only produces a dense set.

\begin{proof}[Proof of Theorem~\ref{thm:dvppairs} (assuming Theorems~\ref{thm:infodim} and~\ref{thm:real})]
Let $d$ be a compatible metric on $X$. By Theorem~\ref{thm:infodim} and~\eqref{eq:infobound},
\begin{equation}\label{eq:dvpchain}
\begin{gathered}
\dim(X,P)\le\sup_{\mu\in P}\underline{\dim}_{\mathrm R}(X,d,\mu)\le\underline{\dim}_{\mathrm B}(X,P,d),\\
\sup_{\mu\in P}\underline{\dim}_{\mathrm R}(X,d,\mu)\le\sup_{\mu\in P}\overline{\dim}_{\mathrm R}(X,d,\mu)\le\overline{\dim}_{\mathrm B}(X,P,d).
\end{gathered}
\end{equation}
If $f$ is as in Theorem~\ref{thm:real}(b), then $d_f$ is a compatible metric with $\overline{\dim}_{\mathrm B}(X,P,d_f)\le\dim(X,P)$, so all quantities in~\eqref{eq:dvpchain} are equal to $\dim(X,P)$ for $d=d_f$. If $f$ is as in Theorem~\ref{thm:real}(c), the same holds for the quantities in the first line of~\eqref{eq:dvpchain}.
\end{proof}

In mean dimension theory, the proofs of the corresponding results work with long orbit segments, and the marker property is used to divide orbits into such segments in a uniform way~\cite{L,LT}. Conversely, no orbit segments enter our proofs. They adapt classical arguments, in which every maximum over points becomes a supremum of averages against invariant measures.

\subsection{Double variational principle for mean dimension}\label{sec:intrommd}
Let $\lmdimM(X,T,d)\le\umdimM(X,T,d)$ be the lower and upper metric mean dimensions of a $\Z$-action $(X,T)$ with respect to a compatible metric $d$ (\S\ref{sec:mmd}). By~\cite[Theorem~4.2]{LW},
\begin{equation}\label{eq:LW}
\mdim(X,T)\le\lmdimM(X,T,d)\qquad\text{for every compatible metric }d.
\end{equation}
As a consequence of the variational principle of Gutman and \'Spiewak~\cite{GS}, we show that the metric mean dimensions are at most the dynamical box dimensions (Proposition~\ref{prop:dom}). Together with Theorem~\ref{thm:real}(b), this shows that every $\Z$-action admits a compatible metric $d$ with
\begin{equation}\label{eq:mmdchain}
\mdim(X,T)\le\lmdimM(X,T,d)\le\umdimM(X,T,d)\le\dim(X,T).
\end{equation}
The inequalities~\eqref{eq:mmdchain} suggest replacing the marker property by the more general assumption $\mdim(X,T)=\dim(X,T)$, which suffices for the double variational principle of Lindenstrauss and Tsukamoto. Indeed, a $\Z$-action $(X,T)$ has the \emph{marker property} if for every $N$ there is an open set $U\subset X$ with $U\cap T^{-n}U=\emptyset$ for $1\le n\le N$ and $\bigcup_{n\in\Z}T^nU=X$, and such $\Z$-actions satisfy $\mdim(X,T)=\dim(X,T)$~\cite{Me}. Moreover, Shi~\cite{Sh} constructed an aperiodic $\Z$-action without the marker property for which $\mdim(X,T)=\dim(X,T)$.

Let $\mu\in\Prob(X,T)$, and denote by $\lrdim(X,T,d,\mu)\le\urdim(X,T,d,\mu)$ the lower and upper \emph{rate distortion dimensions} of $\mu$~\cite[(1.2)]{LT} (see the definition in~\S\ref{sec:rdim}). Roughly speaking, they measure the growth rate, in units of $\log(1/\eps)$, of the least rate of a description of the process $(T^nx)_{n\in\Z}$, $x\sim\mu$, with average distortion less than $\eps$.

\begin{maincorollary}[Double variational principle for mean dimension]\label{cor:dvp}
Let $(X,T)$ be a $\Z$-action with $\mdim(X,T)=\dim(X,T)$. Then
\begin{equation}\label{eq:dvprdim}
\mdim(X,T)=\min_d\sup_{\mu\in\Prob(X,T)}\urdim(X,T,d,\mu)=\min_d\sup_{\mu\in\Prob(X,T)}\lrdim(X,T,d,\mu),
\end{equation}
and the dynamical rate distortion dimensions can be replaced by the static information dimensions:
\begin{equation}\label{eq:dvpR}
\mdim(X,T)=\min_d\sup_{\mu\in\Prob(X,T)}\overline{\dim}_{\mathrm R}(X,d,\mu)=\min_d\sup_{\mu\in\Prob(X,T)}\underline{\dim}_{\mathrm R}(X,d,\mu),
\end{equation}
where $d$ ranges over all compatible metrics on $X$.
\end{maincorollary}

For $\Z$-actions with the marker property, \eqref{eq:dvprdim} is~\cite[Theorem~1.1]{LT}. Thus Corollary~\ref{cor:dvp} reduces the role of the marker property in~\cite{LT} to the identity $\mdim(X,T)=\dim(X,T)$, and together with~\eqref{eq:mmdchain} it answers~\cite[Problems~1.5 and~1.6]{LT} for every $\Z$-action satisfying this condition. To our knowledge, the static formula~\eqref{eq:dvpR} is new even under the marker property. The condition $\mdim(X,T)=\dim(X,T)$ is necessary for~\eqref{eq:dvpR}, by Theorem~\ref{thm:dvp}. For the identity map $T=\id_X$, we have $\mdim(X,\id_X)=0$ and $\dim(X,\id_X)=\dim X$. Thus~\eqref{eq:dvpR} fails whenever $\dim X>0$ and $T=\id_X$.

\subsection{Organization}
Section~\ref{sec:prelim} collects definitions and basic facts: covers and the dimension of topological-measure pairs, nerves, metric mean dimension and maps into Banach spaces. Section~\ref{sec:boxbasics} contains the definition and basic properties of dynamical box dimensions. Section~\ref{sec:proofC} proves Theorem~\ref{thm:infodim}. Section~\ref{sec:proofB} proves parts~(b) and~(c) of Theorem~\ref{thm:real}. Section~\ref{sec:mmdproofs} proves Corollary~\ref{cor:dvp}. In Appendix~\ref{sec:fullshift} we show that the dynamical box dimensions of the full shift over $[0,1]^k$ with its standard metric are infinite. We then show that this is unavoidable for every dimension with three natural properties of box dimension, as long as the metric makes the shift Lipschitz. In Appendix~\ref{sec:swapproof} we give an equivalent formulation of the dynamical box dimensions.

%=====================================================================
\section{Preliminaries}\label{sec:prelim}

\subsection{Covers and dimensions}\label{sec:dim}
We fix a compatible metric $d_X$ on $X$ and write $B(x,r)$ for open $d_X$-balls. All covers are finite and open. A cover $\cV$ \emph{refines} a cover $\cU$, written $\cV\succeq\cU$, if each member of $\cV$ is contained in a member of $\cU$. For $x\in X$ let
\[
\ord(\cV,x):=\#\{V\in\cV:\ x\in V\}-1,\qquad \ord(\cV):=\max_{x\in X}\ord(\cV,x).
\]
The function $\ord(\cV,\cdot)$ takes values in $\{0,\dots,|\cV|-1\}$. It is lower semicontinuous, since $\{x:\ord(\cV,x)\ge j\}$ is the union of the intersections of $j+1$ members of $\cV$. With the weak$^*$ topology, $\Prob(X)$ is compact. For a TDS $(X,\Gamma)$ the set $\Prob(X,\Gamma)$ is closed and convex, and it is nonempty if $\Gamma$ is amenable, for instance if $\Gamma=\Z$~\cite{W}.

\begin{definition}[Meyerovitch~{\cite[(2)]{Me}}]\label{def:dim}
For covers $\cU,\cV$ of $X$ and a set $P\subset\Prob(X)$ put
\[
\ord(\cV,P):=\sup_{\mu\in P}\int_X\ord(\cV,x)\,d\mu(x),\qquad
\dim(\cU,P):=\inf_{\cV\succeq\cU}\ord(\cV,P),
\]
and $\dim(X,P):=\sup_{\cU}\dim(\cU,P)$. For a TDS $(X,\Gamma)$ we write $\ord(\cV,\Gamma)$, $\dim(\cU,\Gamma)$ and $\dim(X,\Gamma)$ for these quantities with $P=\Prob(X,\Gamma)$, and $\ord(\cV,T)$, $\dim(\cU,T)$ and $\dim(X,T)$ if $\Gamma=\Z$ is generated by $T$. The \emph{dynamical dimension} of $(X,\Gamma)$ is $\dim(X,\Gamma)$.
\end{definition}

\begin{example}\label{ex:id}
If $T=\id_X$, then every Dirac measure is invariant, so $\ord(\cV,\id_X)=\ord(\cV)$, and $\dim(X,\id_X)=\sup_\cU\min_{\cV\succeq\cU}\ord(\cV)$ is the covering dimension of $X$.
\end{example}

For comparison we recall mean dimension~\cite{G,LW}. Let $\cD(\cU):=\min_{\cV\succeq\cU}\ord(\cV)$, let $\cU\vee\cV:=\{U\cap V:U\in\cU,\,V\in\cV\}$, and let $\cU_0^{N-1}:=\cU\vee T^{-1}\cU\vee\dots\vee T^{-(N-1)}\cU$. Then
\[
\mdim(\cU,T):=\lim_{N\to\infty}\frac{\cD(\cU_0^{N-1})}{N},\qquad \mdim(X,T):=\sup_\cU\mdim(\cU,T),
\]
where the limit exists by subadditivity. Mean dimension is used only in the introduction and in the proof of Corollary~\ref{cor:dvp}.

\subsection{Simplicial complexes and nerves}\label{sec:nerve}
A \emph{finite simplicial complex} $K$ is a finite family of geometric simplices in a Euclidean space, closed under taking faces, any two of which meet in a common face or not at all. We identify $K$ with the union of its simplices, with the Euclidean distance $|\cdot|$. Each $p\in K$ lies in the relative interior of exactly one simplex $\sigma_K(p)$, its \emph{carrier}, and the simplices of $K$ that contain $p$ are those having $\sigma_K(p)$ as a face. Let $\Ver(K)$ be the set of vertices of $K$. The \emph{open star} of $v\in\Ver(K)$ is $\mathrm{st}_K(v):=\{p\in K:\ v\text{ is a vertex of }\sigma_K(p)\}$. The open stars are open and cover $K$.

Let $\cV$ be a cover of $X$ without empty members. Throughout the paper we use the partition of unity
\[
\varphi_V:=\frac{\psi_V}{\sum_{W\in\cV}\psi_W},\qquad \psi_V(x):=d_X(x,X\setminus V)\quad(\psi_V:\equiv1\text{ if }V=X),
\]
for which $\{x:\varphi_V(x)>0\}=V$ for every $V\in\cV$. Let $(e_V)_{V\in\cV}$ be the standard basis of $\R^\cV$. The \emph{nerve} $K(\cV)$ is the complex formed by the simplices $\co\{e_V:V\in\tau\}$ with $\tau\subset\cV$ nonempty and $\bigcap\tau\ne\emptyset$, and the \emph{nerve map} is $\pi_\cV(x):=\sum_V\varphi_V(x)e_V$. Since $\varphi_V(x)>0$ exactly when $x\in V$, the point $\pi_\cV(x)$ lies in $K(\cV)$, and
\begin{equation}\label{eq:nerve}
\sigma_{K(\cV)}\bigl(\pi_\cV(x)\bigr)=\co\{e_V:\ x\in V\in\cV\},\quad\text{so}\quad \dim\sigma_{K(\cV)}\bigl(\pi_\cV(x)\bigr)=\ord(\cV,x).
\end{equation}
Moreover $\pi_\cV^{-1}(\mathrm{st}_{K(\cV)}(e_V))=V$ for every $V\in\cV$, and if $\pi_\cV(x)=\pi_\cV(y)$, then $x$ and $y$ lie in a common member of $\cV$: for $V\ni x$ we have $\varphi_V(y)=\varphi_V(x)>0$, so $y\in V$. In particular, if every member of $\cV$ has diameter less than $\eps$ for a compatible metric $d$, then $\pi_\cV$ is an $\eps$-embedding for $d$. For an arbitrary partition of unity subordinate to $\cV$ one only has $\{\varphi_V>0\}\subset V$, and~\eqref{eq:nerve} holds with $\subset$ and $\le$. This would suffice for all our purposes, but the choice above turns these inclusions into equalities.

The \emph{barycentric subdivision} $K'$ of $K$ consists of the simplices spanned by the barycentres of chains $\Delta_0\subsetneq\dots\subsetneq\Delta_k$ of simplices of $K$. Such a simplex has dimension $k\le\dim\Delta_k$, and its relative interior lies in the relative interior of $\Delta_k$. By induction on the number of subdivisions, every iterated barycentric subdivision $K'$ of $K$ satisfies
\begin{equation}\label{eq:subdiv}
\sigma_{K'}(p)\subset\sigma_K(p)\qquad(p\in K),
\end{equation}
and the diameters of the simplices of iterated barycentric subdivisions tend to $0$~\cite{Mu}.
\subsection{Metric mean dimension}\label{sec:mmd}
Let $d$ be a compatible metric on $X$, and put $d_n(x,y):=\max_{0\le k<n}d(T^kx,T^ky)$ for $n\ge1$. For $\eps>0$ and $n\ge1$ let
\[
\mathcal N_n(\eps)=\mathcal N_n(X,T,d,\eps):=\min\bigl\{|\alpha|:\ \alpha\text{ a finite open cover of }X,\ \mesh(\alpha,d_n)<\eps\bigr\}.
\]
This number is finite, since finitely many open $d_n$-balls of radius $\eps/3$ cover $X$. If $\mesh(\alpha,d_n)<\eps$ and $\mesh(\beta,d_m)<\eps$, then $\mesh(\alpha\vee T^{-n}\beta,d_{n+m})<\eps$. Hence $\log\mathcal N_n(\eps)$ is subadditive in $n$, and
\[
S(X,T,d,\eps):=\lim_{n\to\infty}\frac{\log\mathcal N_n(\eps)}{n}=\inf_{n\ge1}\frac{\log\mathcal N_n(\eps)}{n}.
\]
The \emph{lower metric mean dimension} is
\[
\lmdimM(X,T,d):=\liminf_{\eps\to0}\frac{S(X,T,d,\eps)}{\log(1/\eps)},
\]
and the upper one, $\umdimM$, is defined with $\limsup$.

\subsection{Maps into a Banach space}\label{sec:shift}
Throughout the paper, $\Ban$ is an infinite-dimensional Banach space, $C(X,\Ban)$ carries the norm $\norm{\cdot}_\infty$, and $d_f(x,y)=\norm{f(x)-f(y)}$ for $f\in C(X,\Ban)$, as in the introduction.

\emph{Scaling.} Let $f\in C(X,\Ban)$, $\lambda\ne0$ and $v\in\Ban$. Then $d_{\lambda f+v}=|\lambda|\,d_f$, and $\lambda f+v$ is injective if and only if $f$ is. For every compatible metric $d$, the $(|\lambda|d,\eps)$-fine partitions are the $(d,\eps/|\lambda|)$-fine ones and $S(X,T,|\lambda|d,\eps)=S(X,T,d,\eps/|\lambda|)$, and $\log(|\lambda|/\eps)/\log(1/\eps)\to1$ as $\eps\to0$. So, if $f$ is injective, the dynamical box dimensions (Definition~\ref{def:boxdim}) of $(X,P,d_{\lambda f+v})$ are those of $(X,P,d_f)$ for every $P\subset\Prob(X)$, and for a $\Z$-action the same holds for the metric mean dimensions. Consequently, to show that a set of injective maps defined by bounds on these dimensions is dense in $C(X,\Ban)$, it suffices to approximate every $f^0$ with $\norm{f^0}_\infty<1$ within every $\kappa$ with $0<\kappa<1-\norm{f^0}_\infty$. Indeed, for arbitrary $f^0$ and $\kappa>0$ put $\lambda:=2\norm{f^0}_\infty+1$, approximate $f^0/\lambda$ within $\min(\kappa/\lambda,1/4)$, and multiply the approximating map by $\lambda$. As in~\cite[\S5.3]{LT}, this keeps all polytopes in the proofs inside the closed unit ball of $\Ban$.

%=====================================================================
\section{Dynamical box dimensions}\label{sec:boxbasics}
Throughout this section, $(X,P)$ is a TMP and $d$ is a compatible metric on $X$. Covering numbers can be computed through fine partitions and their entropy. Since a set and its closure have the same diameter, a cover of $X$ by $N(X,d,\eps)$ sets of diameter less than $\eps$ can be made disjoint, so $N(X,d,\eps)$ is the least number of members of a $(d,\eps)$-fine partition. Moreover, $H_\mu(\zeta)\le\log|\zeta|$ for every partition $\zeta$ and every $\mu\in\Prob(X)$, with equality when all members of $\zeta$ have the same measure. It follows that, for $0<\eps<1$,
\begin{equation}\label{eq:Ninfsup}
\frac{\log N(X,d,\eps)}{\log(1/\eps)}=\min_{\mesh(\zeta,d)<\eps}\ \max_{\mu\in\Prob(X)}\frac{H_\mu(\zeta)}{\log(1/\eps)}.
\end{equation}
Since a maximum over points is a maximum of averages against probability measures, the dimension $\cD(\cU)=\min_{\cV\succeq\cU}\ord(\cV)$ of a given cover $\cU$, as in~\S\ref{sec:dim}, can be written as
\[
\cD(\cU)=\min_{\cV\succeq\cU}\ \max_{\mu\in\Prob(X)}\int_X\ord(\cV,x)\,d\mu(x),
\]
which has the same shape as~\eqref{eq:Ninfsup}. Since $\cD$ does not decrease under refinement, and every cover is refined by all covers of sufficiently small mesh, $\cD(\cU)$ converges to $\dim X$ as the mesh of $\cU$ tends to $0$, just as the lower and upper limits of the left-hand side of~\eqref{eq:Ninfsup} as $\eps\to0$ are the lower and upper box dimensions of $(X,d)$. The cover $\cU$ plays the role of the scale $\eps$, the refinement $\cV$ that of the $(d,\eps)$-fine partition $\zeta$, and the average order $\int\ord(\cV,x)\,d\mu(x)$ that of the normalized entropy $H_\mu(\zeta)/\log(1/\eps)$. In both formulas, the cover or the partition is chosen before the measure. Definition~\ref{def:dim} restricts $\mu$ in the formula for $\cD(\cU)$ to the measures in $P$, and the same restriction in~\eqref{eq:Ninfsup} leads to the following definition.

\begin{definition}\label{def:boxdim}
Let $(X,P)$ be a TMP and $d$ a compatible metric on $X$. For $\eps>0$ let
\[
\mathcal C(X,P,d,\eps):=\inf_{\mesh(\zeta,d)<\eps}\ \sup_{\mu\in P}H_\mu(\zeta).
\]
The \emph{lower} and \emph{upper dynamical box dimensions} of $(X,P,d)$ are
\[
\underline{\dim}_{\mathrm B}(X,P,d):=\liminf_{\eps\to0}\frac{\mathcal C(X,P,d,\eps)}{\log(1/\eps)},\qquad
\overline{\dim}_{\mathrm B}(X,P,d):=\limsup_{\eps\to0}\frac{\mathcal C(X,P,d,\eps)}{\log(1/\eps)}.
\]
For a TDS $(X,\Gamma)$ we write $\mathcal C(X,\Gamma,d,\eps)$, $\underline{\dim}_{\mathrm B}(X,\Gamma,d)$ and $\overline{\dim}_{\mathrm B}(X,\Gamma,d)$ for these quantities with $P=\Prob(X,\Gamma)$, and $\mathcal C(X,T,d,\eps)$, $\underline{\dim}_{\mathrm B}(X,T,d)$ and $\overline{\dim}_{\mathrm B}(X,T,d)$ if $\Gamma=\Z$ is generated by $T$.
\end{definition}

The lower and upper dynamical box dimensions can equivalently be expressed in terms of the $\eps$-entropies $H_\mu(d,\eps)$ from~\S\ref{sec:introdvp}. We prove the following formulas in Appendix~\ref{sec:swapproof}.
\begin{equation}\label{eq:swap}
\begin{gathered}
\underline{\dim}_{\mathrm B}(X,P,d)=\liminf_{\eps\to0}\frac{\sup_{\mu\in P}H_\mu(d,\eps)}{\log(1/\eps)},\\
\overline{\dim}_{\mathrm B}(X,P,d)=\limsup_{\eps\to0}\frac{\sup_{\mu\in P}H_\mu(d,\eps)}{\log(1/\eps)}.
\end{gathered}
\end{equation}
For $P=\Prob(X)$, the left-hand sides are the box dimensions of $(X,d)$ by~\eqref{eq:Ninfsup}, and~\eqref{eq:swap} is the classical fact that the lower and upper box dimensions of $(X,d)$ are the lower and upper limits of $\sup_{\mu\in\Prob(X)}H_\mu(d,\eps)/\log(1/\eps)$. This case follows directly from the uniform measure $\mu_S$ on a maximal set $S\subset X$ whose distinct points are at distance at least $\eps$: every set of diameter less than $\eps$ contains at most one point of $S$, and the balls of radius $\eps$ around the points of $S$ cover $X$, so
\[
\log N(X,d,3\eps)\le\log|S|=H_{\mu_S}(d,\eps)\le\sup_{\mu\in\Prob(X)}H_\mu(d,\eps)\le\log N(X,d,\eps).
\]
Thus~\eqref{eq:swap} extends this fact from $\Prob(X)$ to arbitrary TMP. Moreover, the right-hand sides of~\eqref{eq:swap} differ from $\sup_{\mu\in P}\underline{\dim}_{\mathrm R}(X,d,\mu)$ and $\sup_{\mu\in P}\overline{\dim}_{\mathrm R}(X,d,\mu)$ only in the order of the supremum over $\mu$ and the limit as $\eps\to0$. Since a supremum of lower (upper) limits is at most the lower (upper) limit of the suprema, \eqref{eq:swap} immediately gives
\begin{equation}\label{eq:infobound}
\begin{gathered}
\sup_{\mu\in P}\underline{\dim}_{\mathrm R}(X,d,\mu)\le\underline{\dim}_{\mathrm B}(X,P,d),\\
\sup_{\mu\in P}\overline{\dim}_{\mathrm R}(X,d,\mu)\le\overline{\dim}_{\mathrm B}(X,P,d).
\end{gathered}
\end{equation}
By~\eqref{eq:Ninfsup}, $\mathcal C(X,P,d,\eps)\le\log N(X,d,\eps)$ for $0<\eps<1$, with equality for $P=\Prob(X)$. So the dynamical box dimensions are at most the box dimensions of $(X,d)$, and equal to them for $T=\id_X$. At the other extreme, if $\mu$ is the only invariant measure, then $\mathcal C(X,T,d,\eps)=H_\mu(d,\eps)$, and the dynamical box dimensions are the information dimensions of $\mu$. Like box dimension, the dynamical box dimensions depend on the metric. For the full shift over $[0,1]^k$ with its standard metric they are infinite, although its dynamical dimension is $k$ (see an axiomatic reasoning in Appendix~\ref{sec:fullshift}).

%=====================================================================
\section{A Frostman-type inequality: Theorem~\ref{thm:infodim}}\label{sec:proofC}
Throughout this section, $(X,P)$ is a TMP with $P\ne\emptyset$, $d$ is a compatible metric on $X$, and $B_d(x,r):=\{y:\ d(x,y)<r\}$.

The proof uses the walls of Szpilrajn's argument for the inequality $\dim X\le\dim_{\mathrm H}(X,d)$~\cite{Sz,HW}, that is, spheres around the points of a net, but with random radii of order $\delta$. For every choice of the radii, some measure in $P$ sees on average at least $\dim(\cU,P)$ walls through a point (Lemma~\ref{lem:closedcover}). Choosing the radii at random and then a point according to such a measure gives a random point, distributed according to some $\mu\in P$, that lies on at least $\dim(\cU,P)$ walls on average. On the other hand, a set of diameter less than $\eps$ meets $k$ walls only with probability at most about $(\eps/\delta)^k$. So the random point can lie on many walls only if its member of a $(d,\eps)$-fine partition $\zeta$ has small $\mu$-measure, and this gives $H_\mu(\zeta)\ge\dim(\cU,P)\log(\delta/\eps)-c$.

\subsection{Walls and cells}\label{sec:walls}
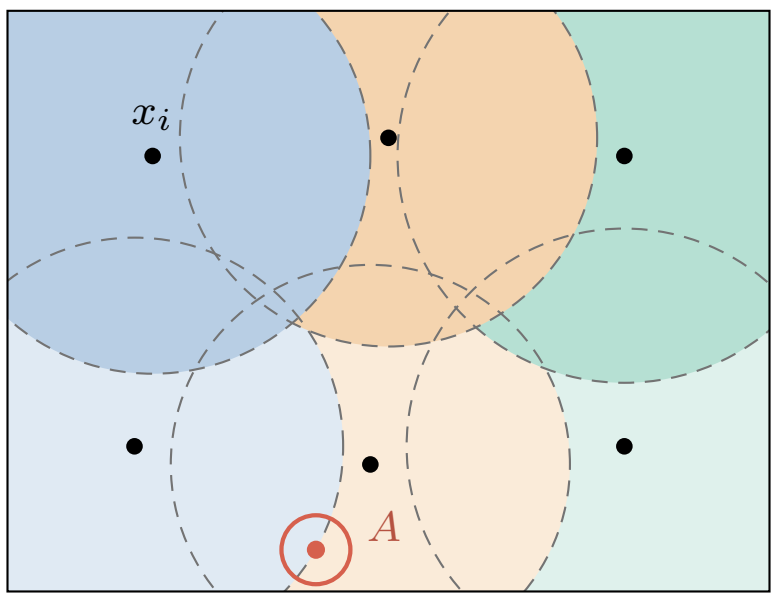
\begin{figure}[t]
\centering
\begin{tikzpicture}[scale=1.2]
\begin{scope}
\clip (0,0) rectangle (4.2,3.2);
\fill[c3!14] (3.4,0.8) circle (1.2);
\fill[c2!16] (2.0,0.7) circle (1.1);
\fill[c1!14] (0.7,0.8) circle (1.15);
\fill[c3!32] (3.4,2.4) circle (1.25);
\fill[c2!34] (2.1,2.5) circle (1.15);
\fill[c1!32] (0.8,2.4) circle (1.2);
\foreach \x/\y/\r in {0.8/2.4/1.2, 2.1/2.5/1.15, 3.4/2.4/1.25, 0.7/0.8/1.15, 2.0/0.7/1.1, 3.4/0.8/1.2}
  \draw[black!55,densely dashed] (\x,\y) circle (\r);
\end{scope}
\draw (0,0) rectangle (4.2,3.2);
\foreach \x/\y in {0.8/2.4, 2.1/2.5, 3.4/2.4, 0.7/0.8, 2.0/0.7, 3.4/0.8} \fill (\x,\y) circle (1.3pt);
\node[font=\scriptsize,anchor=south] at (0.8,2.43) {$x_i$};
\fill[c4] (1.70,0.23) circle (0.05);
\draw[c4,thick] (1.70,0.23) circle (0.19);
\node[font=\scriptsize,text=c4!85!black,anchor=west] at (1.87,0.36) {$A$};
\end{tikzpicture}
\caption{Walls and cells. The walls $S_i(r)=\{d(\cdot,x_i)=r_i\}$ (dashed) around the points $x_i$ of a net, and the cells $Q_i(r)$ (shaded). A point lies in at most one more closed cell than walls (Claim~\ref{cl:cells}). A set $A$ of diameter less than $\eps$ (red) meets the wall $S_i(r)$ only if $r_i$ lies in an interval of length less than $\eps$, which has probability at most $\eps/(3\delta)$ for a random radius $r_i$.}
\label{fig:spheres}
\end{figure}

Let $\delta>0$. Choose $x_1,\dots,x_q\in X$ with $X=\bigcup_{i=1}^qB_d(x_i,3\delta)$, and put $q':=\max_{z\in X}\#\{i:\ d(x_i,z)<9\delta\}$. Let $\mathcal R:=[3\delta,6\delta]^q$. For a \emph{radius vector} $r=(r_1,\dots,r_q)\in\mathcal R$ and $1\le i\le q$ put
\[
S_i(r):=\{y:\ d(y,x_i)=r_i\},\quad Q_i(r):=B_d(x_i,r_i)\setminus\bigcup_{l<i}B_d(x_l,r_l),\quad F_i(r):=\overline{Q_i(r)}.
\]
The spheres $S_i(r)$ are the \emph{walls}, and the sets $Q_i(r)$ are the \emph{cells} (Figure~\ref{fig:spheres}).

\begin{claim}\label{cl:cells}
Let $r\in\mathcal R$. The sets $Q_1(r),\dots,Q_q(r)$ are pairwise disjoint and cover $X$, each $F_i(r)$ has diameter at most $12\delta$, and
\[
\#\{i:\ y\in F_i(r)\}\le1+\#\{i:\ y\in S_i(r)\}\qquad\text{for every }y\in X.
\]%
\end{claim}

\begin{proof}
We write $S_i$, $Q_i$ and $F_i$ for $S_i(r)$, $Q_i(r)$ and $F_i(r)$. Since $r_i\ge3\delta$, the balls $B_d(x_i,r_i)$ cover $X$, and $y$ belongs to $Q_i$ exactly for the least $i$ with $y\in B_d(x_i,r_i)$. Next, $F_i\subset\{y:\ d(y,x_i)\le r_i\}$, so $\diam F_i\le2r_i\le12\delta$. Let $i_1<\dots<i_t$ be the indices with $y\in F_i$, and let $s<t$. The set $Q_{i_t}$ is contained in the closed set $X\setminus B_d(x_{i_s},r_{i_s})$, hence so is $F_{i_t}$, and $d(y,x_{i_s})\ge r_{i_s}$. Since also $d(y,x_{i_s})\le r_{i_s}$, we get $y\in S_{i_s}$ for $s=1,\dots,t-1$.
\end{proof}

\subsection{Closed covers}\label{sec:closedcovers}
The closed sets $F_i(r)$ cover $X$. The following lemma passes from closed covers to open covers.

\begin{lemma}[Closed covers]\label{lem:closedcover}
Let $\cU$ be a cover of $X$, and let $F_1,\dots,F_m$ be closed subsets of $X$ that cover $X$, each of which is contained in a member of $\cU$. Then
\[
\dim(\cU,P)\le\sup_{\mu\in P}\int_X\bigl(\#\{j:\ x\in F_j\}-1\bigr)\,d\mu(x).
\]
\end{lemma}

\begin{proof}
Let $a$ be the right-hand side and $t>a$. For $v>0$ and $x\in X$ let $h_v(x):=\#\{j:\ d(x,F_j)\le v\}$, with $d(x,\emptyset):=\infty$. Since the sets $\{d(\cdot,F_j)\le v\}$ are closed, $h_v$ is upper semicontinuous, and since the sets $F_j$ are closed, $h_v(x)$ decreases to $\#\{j:\ x\in F_j\}$ as $v\downarrow0$. By the Portmanteau theorem, the functions $\mu\mapsto\int h_v\,d\mu-1$ are upper semicontinuous on $P$, and by dominated convergence they decrease to a function less than $t$ as $v\downarrow0$. So the open sets $\{\mu\in P:\ \int h_v\,d\mu-1<t\}$ increase as $v\downarrow0$ and cover the compact set $P$, and we fix $v>0$ such that one of them is $P$. Each nonempty $F_j$ is compact and lies in an open member $U_j$ of $\cU$, so, decreasing $v$, we may also assume that $v<d(F_j,X\setminus U_j)$ for all such $j$. Then the nonempty sets $O_j:=\{x:\ d(x,F_j)<v\}$ satisfy $F_j\subset O_j\subset U_j$, so they form a cover $\cV\succeq\cU$, and
\[
\ord(\cV,x)\le\#\{j:\ x\in O_j\}-1\le h_v(x)-1\qquad\text{for every }x\in X.
\]
Hence $\dim(\cU,P)\le\ord(\cV,P)\le t$, and letting $t\downarrow a$ proves the lemma.
\end{proof}

\subsection{Proof of Theorem~\ref{thm:infodim}}\label{sec:proofCmain}
Let $\cU$ be a cover of $X$, and put $s:=\dim(\cU,P)$; then $0\le s\le|\cU|-1$, since $\cU\succeq\cU$. Let $\lambda>0$ be a Lebesgue number of $\cU$ for $d$, so that every subset of $X$ of $d$-diameter less than $\lambda$ lies in a member of $\cU$, put $\delta:=\lambda/13$, and choose $x_1,\dots,x_q$, $q'$ and $\mathcal R$ as in \S\ref{sec:walls}. Let $\mathbb P$ be the uniform probability measure on $\mathcal R$, under which the coordinates $r_1,\dots,r_q$ of the radius vector are independent and uniformly distributed on $[3\delta,6\delta]$, and let
\[
G(r,x):=\#\{i:\ x\in S_i(r)\}=\#\{i:\ d(x,x_i)=r_i\}\qquad(r\in\mathcal R,\ x\in X)
\]
be the number of walls through $x$.

\emph{Step 1: many walls for each radius vector.} Let $r\in\mathcal R$. By Claim~\ref{cl:cells}, the closed sets $F_1(r),\dots,F_q(r)$ cover $X$ and have diameter at most $12\delta<\lambda$, so each of them lies in a member of $\cU$. Moreover, $\#\{i:\ x\in F_i(r)\}-1\le G(r,x)$ for every $x\in X$. Hence Lemma~\ref{lem:closedcover} gives
\begin{equation}\label{eq:manywalls}
\sup_{\nu\in P}\int_XG(r,x)\,d\nu(x)\ge s\qquad\text{for every }r\in\mathcal R.
\end{equation}

\emph{Step 2: a joint measure.} To avoid a measurable choice of the measures $\nu_r$, we obtain $\Pi$ as a limit. For $n\ge1$ let $\mathbb P_n$ be the uniform probability measure on the finite set $\mathcal R_n$ of points of $\mathcal R$ whose coordinates lie in $\{3\delta+3\delta(2j-1)/(2n):\ 1\le j\le n\}$. It is standard that $\mathbb P_n\to\mathbb P$ weakly. By~\eqref{eq:manywalls}, for every $r\in\mathcal R_n$ there is $\nu_{n,r}\in P$ with $\int G(r,\cdot)\,d\nu_{n,r}\ge s-1/n$. The measure
\[
\Pi_n:=\frac1{|\mathcal R_n|}\sum_{r\in\mathcal R_n}\delta_r\otimes\nu_{n,r}\in\Prob(\mathcal R\times X)
\]
satisfies $\int G\,d\Pi_n\ge s-1/n$. Its marginals are $\mathbb P_n$ and the average $\mu_n$ of the measures $\nu_{n,r}$, which lies in $P$ since $P$ is convex. Since $\mathcal R\times X$ is compact, a subsequence of $(\Pi_n)$ converges weakly to some $\Pi\in\Prob(\mathcal R\times X)$. Its marginals are $\mathbb P$ and a weak limit $\mu$ of measures $\mu_n$, so $\mu\in P$, since $P$ is closed. The sets $\{(r,x):\ d(x,x_i)=r_i\}$ are closed, so $G$ is bounded and upper semicontinuous on $\mathcal R\times X$, and the Portmanteau theorem gives
\begin{equation}\label{eq:Pi}
\int_{\mathcal R\times X}G\,d\Pi\ge\limsup_{n\to\infty}\int G\,d\Pi_n\ge s .
\end{equation}
For a Borel set $A\subset X$ let $\mathbb P_A(E):=\Pi(E\times A)$ for Borel sets $E\subset\mathcal R$. Since the first marginal of $\Pi$ is $\mathbb P$, we have $\mathbb P_A\le\mathbb P$. Moreover, $\mathbb P_A(\mathcal R)=\mu(A)$.

\emph{Step 3: few walls through small sets.} Let $0<\eps<\delta$ and $\beta:=\delta/\eps$. For a nonempty set $A\subset X$ of diameter less than $\eps$ let $J_i(A):=[\inf_Ad(\cdot,x_i),\sup_Ad(\cdot,x_i)]$ for $1\le i\le q$, and let $G_A(r):=\#\{i:\ r_i\in J_i(A)\}$ for $r\in\mathcal R$.

\begin{claim}\label{cl:moment}
For all $r\in\mathcal R$ and $x\in A$ we have $G(r,x)\le G_A(r)$. Moreover, $\int_{\mathcal R}\beta^{G_A}\,d\mathbb P\le2^{q'}$.
\end{claim}

\begin{proof}
If $x\in A$ and $d(x,x_i)=r_i$, then $r_i\in J_i(A)$, which proves the first assertion. Since $d(\cdot,x_i)$ is $1$-Lipschitz, $J_i(A)$ has length less than $\eps$, so $t_i:=\mathbb P(\{r:\ r_i\in J_i(A)\})\le\eps/(3\delta)$. Fix $z\in A$. If $t_i>0$, then $\inf_Ad(\cdot,x_i)<6\delta$, so $d(z,x_i)<6\delta+\eps<9\delta$, and this holds for at most $q'$ indices $i$. The function $G_A$ is the sum of the indicator functions of the events $r_i\in J_i(A)$, which are independent under $\mathbb P$, so
\[
\int_{\mathcal R}\beta^{G_A}\,d\mathbb P=\prod_{i=1}^q\bigl(1+(\beta-1)t_i\bigr)\le\Bigl(1+\frac13\Bigr)^{q'}\le2^{q'}.\qedhere
\]
\end{proof}

\emph{Step 4: entropy.} Let $\zeta$ be a $(d,\eps)$-fine partition of $X$, and let $A\in\zeta$ with $\mu(A)>0$. By Claim~\ref{cl:moment},
\[
\int_{\mathcal R\times A}G\,d\Pi\le\int_{\mathcal R\times A}G_A(r)\,d\Pi(r,x)=\int_{\mathcal R}G_A\,d\mathbb P_A .
\]
Jensen's inequality for the probability measure $\mathbb P_A/\mu(A)$ and the concave function $\log$, the inequality $\mathbb P_A\le\mathbb P$ and Claim~\ref{cl:moment} give
\[
\frac{\log\beta}{\mu(A)}\int_{\mathcal R}G_A\,d\mathbb P_A\le\log\Bigl(\frac1{\mu(A)}\int_{\mathcal R}\beta^{G_A}\,d\mathbb P_A\Bigr)\le\log\Bigl(\frac1{\mu(A)}\int_{\mathcal R}\beta^{G_A}\,d\mathbb P\Bigr)\le q'+\log\frac1{\mu(A)}.
\]
The members $A$ with $\mu(A)=0$ satisfy $\Pi(\mathcal R\times A)=0$. So multiplying by $\mu(A)$, summing over $A\in\zeta$ and using~\eqref{eq:Pi}, we obtain
\[
s\log\beta\le\log\beta\int_{\mathcal R\times X}G\,d\Pi\le\sum_{A\in\zeta,\ \mu(A)>0}\mu(A)\Bigl(q'+\log\frac1{\mu(A)}\Bigr)=q'+H_\mu(\zeta).
\]
Since $\beta=\delta/\eps$ and $\zeta$ is arbitrary, this is the first assertion of Theorem~\ref{thm:infodim}, with $c:=q'$. Dividing by $\log(1/\eps)$ and letting $\eps\to0$ gives $\underline{\dim}_{\mathrm R}(X,d,\mu)\ge\dim(\cU,P)$, and taking the supremum over $\cU$ proves the second assertion.\hfill$\square$

%=====================================================================
\section{Proof of Theorem~\ref{thm:real}}\label{sec:proofB}

Recall that $\Ban$ is an infinite-dimensional Banach space. Part~(a) of Theorem~\ref{thm:real} was deduced from Theorem~\ref{thm:infodim} in~\S\ref{sec:introdvp}. In this section we prove parts~(b) and~(c). Part~(b) of Theorem~\ref{thm:real} is proved by a construction that follows~\cite[\S5]{LT}: a sequence of polyhedral maps (\S\ref{sec:polymaps}) through finer and finer nerves converges to a map $f$, and the scales between two consecutive steps are counted with the polytopes of the earlier step (\S\S\ref{sec:construction}--\ref{sec:proofBa}). Part~(c) then follows from part~(b) by Lindenstrauss's Baire category argument (\S\ref{sec:proofBb}).

\subsection{Polyhedral maps}\label{sec:polymaps}
For a finite simplicial complex $K$ let $\Hom(K,\Ban)$ be the set of maps $g\colon K\to\Ban$ that are affine on each simplex. Such a map is determined by its values at the vertices, which may be arbitrary points of $\Ban$, and $\sup_K\norm{g-g'}\le\max_v\norm{g(v)-g'(v)}$. For a cover $\cV$ without empty members and $g\in\Hom(K(\cV),\Ban)$, the map
\[
g\circ\pi_\cV(x)=\sum_{V\in\cV}\varphi_V(x)\,g(e_V)
\]
belongs to $C(X,\Ban)$, and we call such maps \emph{polyhedral}. By~\eqref{eq:nerve}, $g\circ\pi_\cV(y)$ lies in the polytope $g(\sigma_{K(\cV)}(\pi_\cV(y)))$, the convex hull of the $\ord(\cV,y)+1$ points $g(e_V)$ with $y\in V$.

\begin{lemma}[Polyhedral approximation]\label{lem:approx}
Let $\ft\in C(X,\Ban)$, $a>0$, $b\ge0$, and let $\cU$ be a cover of $X$ such that $\norm{\ft(x)-\ft(x')}<a$ whenever $x$ and $x'$ lie in a common member of $\cU$. Let $\cV\succeq\cU$ be a cover without empty members, choose $p_V\in V$ for $V\in\cV$, and let $g\in\Hom(K(\cV),\Ban)$ satisfy $\norm{g(e_V)-\ft(p_V)}\le b$ for all $V$. Then $\norm{g\circ\pi_\cV-\ft}_\infty<a+b$.
\end{lemma}

\begin{proof}
Let $y\in X$. If $\varphi_V(y)>0$, then $y\in V$, so $y$ and $p_V$ lie in a common member of $\cU$, and $\norm{g(e_V)-\ft(y)}\le\norm{g(e_V)-\ft(p_V)}+\norm{\ft(p_V)-\ft(y)}<a+b$. Since $g\circ\pi_\cV(y)-\ft(y)=\sum_V\varphi_V(y)\bigl(g(e_V)-\ft(y)\bigr)$, we get $\norm{g\circ\pi_\cV(y)-\ft(y)}<a+b$. The supremum over the compact space $X$ is attained.
\end{proof}

The next lemma is a version of~\cite[Lemma~4.5]{L}.

\begin{lemma}[Covering polytopes]\label{lem:poly}
Let $r\ge0$, let $q_0,\dots,q_r\in\Ban$ with $\norm{q_i}\le1$, and put $C_r:=(4r+2)^r$. For every $\eps\in(0,1]$, the convex hull $\co\{q_0,\dots,q_r\}$ can be covered by at most $C_r\eps^{-r}$ open balls of $\Ban$ of radius $\eps/3$.
\end{lemma}

\begin{proof}
For $r=0$ one ball suffices. Let $r\ge1$, $\delta:=\eps/(4r)$ and $m:=\lceil1/\delta\rceil$. Every point of $\co\{q_0,\dots,q_r\}$ has the form
\[
\Phi(a):=q_0+\sum_{i=1}^ra_i(q_i-q_0),\qquad a\in[0,1]^r .
\]
Let $G:=\{0,\delta,2\delta,\dots,m\delta\}^r$. Each $a\in[0,1]^r$ has some $g\in G$ with $|a_i-g_i|\le\delta/2$ for all $i$, and then, since $\norm{q_i-q_0}\le2$,
\[
\norm{\Phi(a)-\Phi(g)}\le\sum_{i=1}^r|a_i-g_i|\,\norm{q_i-q_0}\le r\delta=\frac\eps4 .
\]
So the balls of radius $\eps/3$ centred at the points $\Phi(g)$, $g\in G$, cover $\co\{q_0,\dots,q_r\}$, and their number is $(m+1)^r\le(1/\delta+2)^r=(4r/\eps+2)^r\le(4r+2)^r\eps^{-r}$.
\end{proof}

\begin{lemma}[Injective maps]\label{lem:inj}
For $\tau>0$ let $\cE_\tau$ be the set of $f\in C(X,\Ban)$ such that $f(x)=f(y)$ implies $d_X(x,y)<\tau$.
\begin{enumerate}[label=\textup{(\alph*)}]
\item Each $\cE_\tau$ is open in $C(X,\Ban)$.
\item For all $q_1,\dots,q_m\in\Ban$ and $\delta>0$ there are affinely independent points $q_1',\dots,q_m'\in\Ban$ with $\norm{q_j'-q_j}<\delta$ for all $j$.
\item Let $\cV$ be a cover without empty members whose members have diameter less than $\tau$, and let $g\in\Hom(K(\cV),\Ban)$ have affinely independent vertex values. Then $g\circ\pi_\cV\in\cE_\tau$.
\item Each $\cE_\tau$ is dense in $C(X,\Ban)$, and the injective maps contain the dense $G_\delta$ set $\bigcap_{k\ge1}\cE_{1/k}$.
\end{enumerate}
\end{lemma}

\begin{proof}
(a) Let $f\in\cE_\tau$. On the compact set $Z_\tau:=\{(x,y):d_X(x,y)\ge\tau\}$ the continuous function $(x,y)\mapsto\norm{f(x)-f(y)}$ is positive, so it is bounded below by some $m>0$ (if $Z_\tau=\emptyset$, then $\cE_\tau=C(X,\Ban)$). If $\norm{g-f}_\infty<m/2$, then $g(x)\ne g(y)$ on $Z_\tau$, so $g\in\cE_\tau$.

(b) We choose $q_1',q_2',\dots$ inductively. Suppose that $q_1',\dots,q_{j-1}'$ are affinely independent, and let $A$ be their affine hull ($A=\emptyset$ for $j=1$). If $q_j\notin A$, put $q_j':=q_j$. Otherwise $A-q_j$ is a finite-dimensional linear subspace of $\Ban$, so there is $v\in\Ban\setminus(A-q_j)$ with $\norm{v}<\delta$, and we put $q_j':=q_j+v$. Then $q_j'\notin A$, and in both cases $q_1',\dots,q_j'$ are affinely independent.

(c) The map $g$ is the restriction to $K(\cV)$ of the affine map $\sum_Vt_Ve_V\mapsto\sum_Vt_Vg(e_V)$ of the simplex $\co\{e_V:V\in\cV\}$, which is injective because the points $g(e_V)$ are affinely independent. So $g(\pi_\cV(x))=g(\pi_\cV(y))$ implies $\pi_\cV(x)=\pi_\cV(y)$. Then $x$ and $y$ lie in a common member of $\cV$ (\S\ref{sec:nerve}), so $d_X(x,y)<\tau$.

(d) Let $\ft\in C(X,\Ban)$ and $\kappa>0$. Choose a cover $\cU$ by sets of diameter less than $\tau$ such that $\norm{\ft(x)-\ft(x')}<\kappa/2$ whenever $x$ and $x'$ lie in a common member of $\cU$, and let $\cV$ consist of the nonempty members of $\cU$. Choose $p_V\in V$ and, by~(b), affinely independent points $g(e_V)\in\Ban$ with $\norm{g(e_V)-\ft(p_V)}<\kappa/2$. By Lemma~\ref{lem:approx} and~(c), $f:=g\circ\pi_\cV$ satisfies $\norm{f-\ft}_\infty<\kappa$ and $f\in\cE_\tau$. So $\cE_\tau$ is dense, and $\bigcap_k\cE_{1/k}$ is a dense $G_\delta$ by~(a) and the Baire category theorem in the Banach space $C(X,\Ban)$. Its members are injective, since $f(x)=f(y)$ implies $d_X(x,y)<1/k$ for every $k$.
\end{proof}

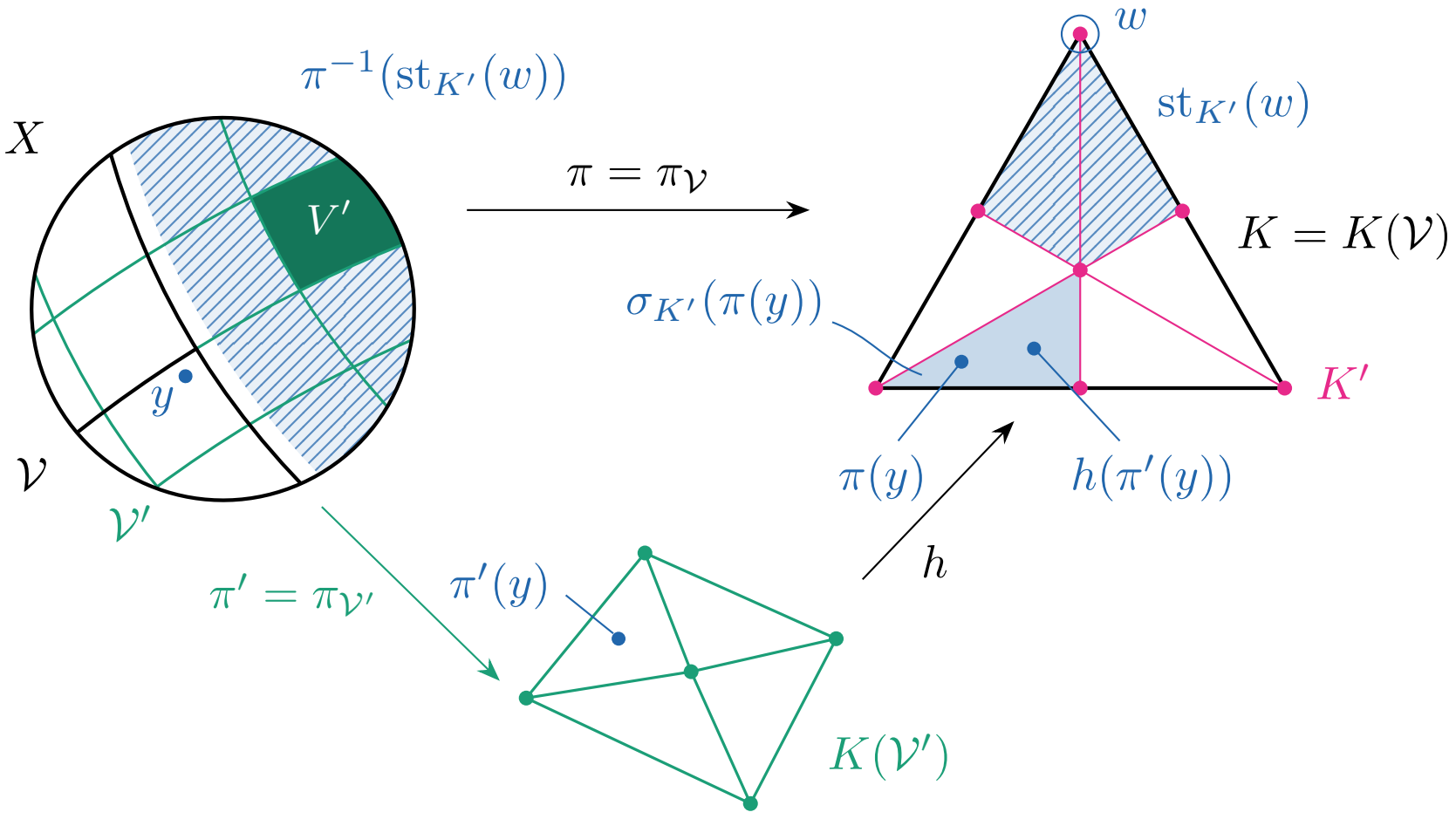
\begin{figure}[t]
\centering
\begin{tikzpicture}[>={Stealth[length=1.8mm]},every node/.style={font=\small}]
% ================= X =================
\begin{scope}[rotate=30]
\tikzset{
 Mz/.style={insert path={(-0.05,1.8) .. controls (-0.42,0.6) and (-0.42,-0.6) .. (-0.05,-1.8)}},
 Ms/.style={insert path={(0.1,1.8) .. controls (-0.27,0.6) and (-0.27,-0.6) .. (0.1,-1.8)}},
 Ma/.style={insert path={(-0.9,1.8) .. controls (-1.27,0.6) and (-1.27,-0.6) .. (-0.9,-1.8)}},
 Mb/.style={insert path={(0.85,1.8) .. controls (0.48,0.6) and (0.48,-0.6) .. (0.85,-1.8)}},
 Pz/.style={insert path={(-1.8,-0.32) .. controls (-0.6,-0.1) and (0.6,-0.1) .. (1.8,-0.32)}},
 Pa/.style={insert path={(-1.8,-1.02) .. controls (-0.6,-0.8) and (0.6,-0.8) .. (1.8,-1.02)}},
 Pb/.style={insert path={(-1.8,0.48) .. controls (-0.6,0.7) and (0.6,0.7) .. (1.8,0.48)}},
}
\begin{scope}
 \clip (0,0) circle (1.45);
 % pi^{-1}(st_{K'}(w)): right of Ms
 \begin{scope}
  \clip[Ms] -- (2,-1.8) -- (2,1.8) -- cycle;
  \fill[c1!10] (-2,-2) rectangle (2,2);
  \fill[pattern=north east lines,pattern color=c1!75] (-2,-2) rectangle (2,2);
 \end{scope}
 % V': right of Mb, above Pz, below Pb
 \begin{scope}
  \clip[Mb] -- (2,-1.8) -- (2,1.8) -- cycle;
  \clip[Pz] -- (1.8,2) -- (-1.8,2) -- cycle;
  \clip[Pb] -- (1.8,-2) -- (-1.8,-2) -- cycle;
  \fill[c3!75!black] (-2,-2) rectangle (2,2);
 \end{scope}
 \node[white,font=\footnotesize] at (1.05,0.2) {$V'$};
 % cover V' (green)
 \draw[c3,semithick,Ma];
 \draw[c3,semithick,Mb];
 \draw[c3,semithick,Pa];
 \draw[c3,semithick,Pb];
 \begin{scope}
  \clip[Mz] -- (2,-1.8) -- (2,1.8) -- cycle;
  \draw[c3,semithick,Pz];
 \end{scope}
 % cover V (black)
 \begin{scope}
  \clip[Mz] -- (-2,-1.8) -- (-2,1.8) -- cycle;
  \draw[thick,Pz];
 \end{scope}
 \draw[thick,Mz];
\end{scope}
\draw[thick] (0,0) circle (1.45);
\fill[c1] (-0.5,-0.3) circle (1.5pt) node[below left=-1.5pt] {$y$};
\end{scope}
\node at (-1.5,1.3) {$X$};
\node at (-1.45,-1.25) {$\cV$};
\node[text=c3] at (-0.7,-1.62) {$\cV'$};
\node[text=c1,anchor=south west] at (0.45,1.45) {$\pi^{-1}(\mathrm{st}_{K'}(w))$};
% ================= K =================
\coordinate (A) at (4.95,-0.6); \coordinate (B) at (8.05,-0.6); \coordinate (C) at (6.5,2.085);
\coordinate (Mab) at (6.5,-0.6); \coordinate (Mbc) at (7.275,0.7425); \coordinate (Mac) at (5.725,0.7425); \coordinate (G) at (6.5,0.295);
\fill[c1!10] (C) -- (Mac) -- (G) -- (Mbc) -- cycle;
\fill[pattern=north east lines,pattern color=c1!75] (C) -- (Mac) -- (G) -- (Mbc) -- cycle;
\fill[c1!25] (A) -- (Mab) -- (G) -- cycle;
\draw[c5] (A) -- (Mbc) (B) -- (Mac) (C) -- (Mab);
\draw[thick] (A) -- (B) -- (C) -- cycle;
\foreach \p in {A,B,C,Mab,Mbc,Mac,G} \fill[c5] (\p) circle (1.6pt);
\draw[c1] (C) circle (4pt);
\node[text=c1,anchor=west] at (6.62,2.2) {$w$};
\node[text=c1,anchor=west] at (6.95,1.55) {$\mathrm{st}_{K'}(w)$};
\node[anchor=west] at (7.55,0.55) {$K=K(\cV)$};
\node[text=c5,anchor=west] at (8.15,-0.55) {$K'$};
\fill[c1] (5.6,-0.4) circle (1.5pt);
\fill[c1] (6.15,-0.3) circle (1.5pt);
\node[text=c1,anchor=east] (sig) at (4.7,0.05) {$\sigma_{K'}(\pi(y))$};
\draw[c1] (4.62,-0.1) to[out=-20,in=160] (5.3,-0.5);
\node[text=c1,anchor=north] (py) at (5.0,-0.97) {$\pi(y)$};
\draw[c1] (5.6,-0.4) -- (5.12,-1.0);
\node[text=c1,anchor=north] (hpy) at (7.05,-0.97) {$h(\pi'(y))$};
\draw[c1] (6.15,-0.3) -- (6.8,-1.0);
% ================= K(V') =================
\coordinate (L) at (2.3,-2.95); \coordinate (T) at (3.2,-1.85); \coordinate (R) at (4.65,-2.5); \coordinate (Bo) at (4.0,-3.75); \coordinate (Ce) at (3.55,-2.75);
\draw[c3,semithick] (L) -- (T) -- (R) -- (Bo) -- cycle (L) -- (Ce) -- (T) (R) -- (Ce) -- (Bo);
\foreach \p in {L,T,R,Bo,Ce} \fill[c3] (\p) circle (1.6pt);
\fill[c1] (3.0,-2.5) circle (1.5pt);
\node[text=c1,anchor=east] at (2.62,-2.1) {$\pi'(y)$};
\draw[c1] (2.6,-2.17) -- (2.96,-2.46);
\node[text=c3,anchor=west] at (4.45,-3.4) {$K(\cV')$};
% ================= arrows =================
\draw[->] (1.85,0.75) -- (4.45,0.75) node[midway,above] {$\pi=\pi_\cV$};
\draw[->,c3] (0.75,-1.5) -- (2.1,-2.82) node[midway,left=3pt] {$\pi'=\pi_{\cV'}$};
\draw[->] (4.85,-2.05) -- (6.0,-0.85) node[pos=0.3,below right=-1pt] {$h$};
\end{tikzpicture}
\caption{Lemma~\ref{lem:refine} when $\cV$ has three members with a common point, so that $K$ is a triangle, and $K'$ is the first barycentric subdivision of $K$. The members of $\cV$ are small open neighbourhoods of the regions cut out by the black curves, and those of $\cV'$ of the regions cut out by all the curves. Since $V'\subset\pi^{-1}(\mathrm{st}_{K'}(w))$ (hatched), the proof may take $h(V')=w$. The point $y$ lies in all three members of $\cV$, so $\pi(y)$ is an interior point of $K$. By the lemma, $h(\pi'(y))$ lies in the simplex $\sigma_{K'}(\pi(y))$ of $K'$ (shaded). Only a part of $K(\cV')$ is drawn.}
\label{fig:refine}
\end{figure}

The next lemma is a version of~\cite[Corollary~5.7]{LT} (see Figure~\ref{fig:refine}).

\begin{lemma}[Refining a nerve map]\label{lem:refine}
Let $\cV$ be a cover without empty members, $\pi=\pi_\cV\colon X\to K=K(\cV)$, and $K'$ an iterated barycentric subdivision of $K$. Let $\cV'$ be a cover without empty members which refines $\{\pi^{-1}(\mathrm{st}_{K'}(w)):\ w\in\Ver(K')\}$, and $\pi'=\pi_{\cV'}$. Then there is a simplicial map $h\colon K(\cV')\to K'$ such that
\[
h(\pi'(y))\in\sigma_{K'}(\pi(y))\subset\sigma_K(\pi(y))\qquad\text{for all }y\in X.
\]
Consequently $g\circ h\in\Hom(K(\cV'),\Ban)$ for every $g\in\Hom(K,\Ban)$.
\end{lemma}

\begin{proof}
For $V'\in\cV'$ choose a vertex $h(V')$ of $K'$ with $V'\subset\pi^{-1}(\mathrm{st}_{K'}(h(V')))$. If $y\in V'$, then $\pi(y)\in\mathrm{st}_{K'}(h(V'))$, that is, $h(V')$ is a vertex of $\sigma_{K'}(\pi(y))$. Hence, for a simplex $\tau'$ of $K(\cV')$ and a point $y\in\bigcap\tau'$, the vertices $h(V')$, $V'\in\tau'$, span a face of $\sigma_{K'}(\pi(y))$. So $h$ extends affinely on each simplex to a simplicial map $K(\cV')\to K'$. By~\eqref{eq:nerve}, $\pi'(y)$ lies in the simplex of $K(\cV')$ spanned by the vertices $e_{V'}$ with $y\in V'$, so $h(\pi'(y))\in\sigma_{K'}(\pi(y))$, and $\sigma_{K'}(\pi(y))\subset\sigma_K(\pi(y))$ by~\eqref{eq:subdiv}. Since $h$ maps each simplex of $K(\cV')$ affinely into a simplex of $K'$, which lies in a simplex of $K$, $g\circ h$ is affine on each simplex of $K(\cV')$.
\end{proof}

\subsection{The construction}\label{sec:construction}
By \S\ref{sec:shift}, to prove Theorem~\ref{thm:real}(b) it suffices to find, for $f^0\in C(X,\Ban)$ with $r_0:=\norm{f^0}_\infty<1$ and $0<\kappa<1-r_0$, an injective $f\in C(X,\Ban)$ with $\norm{f-f^0}_\infty<\kappa$ and $\overline{\dim}_{\mathrm B}(X,P,d_f)\le\dim(X,P)$. If $\dim(X,P)=\infty$, Lemma~\ref{lem:inj}(d) gives such an $f$. So assume $\dim(X,P)<\infty$. For a finite cover $\cV$ and $\theta>0$ let
\[
\eps(\cV,\theta):=\bigl(2^{|\cV|}C_{|\cV|-1}\bigr)^{-1/\theta},
\]
with $C_r$ as in Lemma~\ref{lem:poly}; note that $\eps(\cV,\theta)<1$. We construct, for $k\ge1$, the following data:
\begin{enumerate}[label=\textup{(\roman*)},leftmargin=*]
\item a cover $\cV_k$ without empty members, all of whose members have diameter less than $1/k$, such that $\ord(\cV_k,P)<\dim(X,P)+1/k$, with nerve $K_k:=K(\cV_k)$ and nerve map $\pi_k:=\pi_{\cV_k}$;
\item a map $g_k\in\Hom(K_k,\Ban)$ with affinely independent vertex values, and $f_k:=g_k\circ\pi_k$;
\item a number $\eps_k\in(0,\eps(\cV_k,1/k)]$, with $\eps_1\le\kappa$ and $\eps_{k+1}\le\eps_k/2$;
\item a number $\delta_k\in(0,\eps_k]$, with $\delta_{k+1}\le\delta_k/2$, such that every $F\in C(X,\Ban)$ with $\norm{F-f_k}_\infty<\delta_k$ lies in $\cE_{1/k}$;
\item an iterated barycentric subdivision $K_k'$ of $K_k$ such that every simplex of $K_k'$ has $g_k$-image of diameter less than $\delta_k/16$.
\end{enumerate}

\emph{Step $1$.} Choose a cover $\cU_1$ by sets of diameter less than $1$ such that $\norm{f^0(x)-f^0(x')}<\kappa/2$ whenever $x$ and $x'$ lie in a common member of $\cU_1$. By Definition~\ref{def:dim} there is a cover $\cV_1\succeq\cU_1$ with $\ord(\cV_1,P)<\dim(\cU_1,P)+1\le\dim(X,P)+1$, and after discarding the empty set we may assume that $\cV_1$ has no empty members. Choose $p_V\in V$, and by Lemma~\ref{lem:inj}(b) choose affinely independent points $g_1(e_V)\in\Ban$ within $\kappa/4$ of $f^0(p_V)$. By Lemma~\ref{lem:approx}, $\norm{f_1-f^0}_\infty<3\kappa/4$. Let $\eps_1:=\min(\kappa,\eps(\cV_1,1))$. By Lemma~\ref{lem:inj}(c), $f_1\in\cE_1$, and by Lemma~\ref{lem:inj}(a) there is $\delta_1\in(0,\eps_1]$ as in~(iv). Finally choose $K_1'$ as in~(v).

\emph{Step $k+1$.} Choose a cover $\cU_{k+1}$ by sets of diameter less than $1/(k+1)$ which refines $\{\pi_k^{-1}(\mathrm{st}_{K_k'}(w)):w\in\Ver(K_k')\}$. Definition~\ref{def:dim} gives $\cV_{k+1}\succeq\cU_{k+1}$ as in~(i). Lemma~\ref{lem:refine} gives a simplicial map $h_k\colon K_{k+1}\to K_k'$, and we put
\[
\tilde g_{k+1}:=g_k\circ h_k\in\Hom(K_{k+1},\Ban),\qquad \tilde f_{k+1}:=\tilde g_{k+1}\circ\pi_{k+1},
\]
and $\eps_{k+1}:=\min\bigl(\eps_k/2,\ \eps(\cV_{k+1},1/(k+1))\bigr)$. By Lemma~\ref{lem:inj}(b) there is $g_{k+1}\in\Hom(K_{k+1},\Ban)$ with affinely independent vertex values, each within $\min(\eps_{k+1},\delta_k)/16$ of the corresponding vertex value of $\tilde g_{k+1}$. By Lemma~\ref{lem:inj}(c), $f_{k+1}\in\cE_{1/(k+1)}$, and by Lemma~\ref{lem:inj}(a) there is $\delta_{k+1}\in(0,\min(\eps_{k+1},\delta_k/2)]$ as in~(iv). Finally choose $K_{k+1}'$ as in~(v).

\emph{Estimates.} For every $k$ and $y\in X$, Lemma~\ref{lem:refine} shows that $\tilde f_{k+1}(y)$ and $f_k(y)$ both lie in $g_k(\sigma_{K_k'}(\pi_k(y)))$, a set of diameter less than $\delta_k/16$ (Figure~\ref{fig:upper}(a)), and that
\begin{equation}\label{eq:incl}
\tilde f_{k+1}(y)\in g_k\bigl(\sigma_{K_k}(\pi_k(y))\bigr).
\end{equation}
Hence $\norm{\tilde f_{k+1}-f_k}_\infty<\delta_k/16$. Also $\norm{f_{k+1}-\tilde f_{k+1}}_\infty<\min(\eps_{k+1},\delta_k)/16$, so, since $\delta_k\le\eps_k$ and $\eps_{k+1}\le\eps_k/2$,
\[
\norm{f_{k+1}-f_k}_\infty<\min\Bigl(\frac{3\eps_k}{32},\ \frac{\delta_k}8\Bigr).
\]
Therefore $f_k$ converges uniformly to some $f\in C(X,\Ban)$. Since $\sum_{j\ge k}\eps_j\le2\eps_k$ and $\sum_{j\ge k}\delta_j\le2\delta_k$,
\begin{equation}\label{eq:closef}
\norm{f-\tilde f_{k+1}}_\infty\le\norm{f_{k+1}-\tilde f_{k+1}}_\infty+\sum_{j\ge k+1}\norm{f_{j+1}-f_j}_\infty<\frac{\eps_{k+1}}{16}+\frac{3\eps_{k+1}}{16}=\frac{\eps_{k+1}}4 ,
\end{equation}
$\norm{f-f^0}_\infty<3\kappa/4+3\eps_1/16<\kappa$, and $\norm{f-f_k}_\infty<\delta_k/4<\delta_k$ for every $k$. By~(iv), the last inequality gives $f\in\cE_{1/k}$ for every $k$, so $f$ is injective. Finally, all vertex values of the maps $g_k$ and $\tilde g_{k+1}$ have norm less than $1$. Indeed, the vertex values of $g_1$ have norm less than $r_0+\kappa/4$. The vertex values of $\tilde g_{k+1}=g_k\circ h_k$ are values of $g_k$, hence convex combinations of vertex values of $g_k$, and the vertex values of $g_{k+1}$ differ from those of $\tilde g_{k+1}$ by less than $\eps_{k+1}/16$. Since $\sum_{k\ge1}\eps_{k+1}\le\eps_1\le\kappa$, all these norms are less than $r_0+\kappa/4+\kappa/16<1$.

\subsection{Proof of Theorem~\ref{thm:real}(b)}\label{sec:proofBa}
\begin{figure}[t]
\centering
\begin{tikzpicture}[>={Stealth[length=1.8mm]}]
% ---------------- (a) ----------------
\begin{scope}
\node[font=\small] at (1.75,3.15) {(a) the new map stays in the old carriers};
\coordinate (A) at (0,0); \coordinate (B) at (3.5,0); \coordinate (C) at (1.75,2.75);
\coordinate (G) at (1.75,0.9167); \coordinate (Mab) at (1.75,0); \coordinate (Mbc) at (2.625,1.375); \coordinate (Mac) at (0.875,1.375);
\fill[c1!22] (A) -- (Mab) -- (G) -- cycle;
\draw[thick] (A) -- (B) -- (C) -- cycle;
\draw[c6] (A) -- (G) (B) -- (G) (C) -- (G) (Mab) -- (G) (Mbc) -- (G) (Mac) -- (G);
\fill (0.95,0.22) circle (1.6pt);
\fill[c4] (1.38,0.5) circle (1.6pt);
\begin{scope}[font=\scriptsize]
\fill (0.15,-0.45) circle (1.6pt); \node[anchor=west] at (0.25,-0.45) {$\pi_k(y)$};
\fill[c4] (1.75,-0.45) circle (1.6pt); \node[anchor=west,text=c4!85!black] at (1.85,-0.45) {$h_k(\pi_{k+1}(y))$};
\fill[c1!22] (0.05,-0.95) rectangle (0.25,-0.8); \node[anchor=west] at (0.25,-0.87) {the simplex $\sigma_{K_k'}(\pi_k(y))$ of $K_k'$};
\end{scope}
\end{scope}
% ---------------- (b) ----------------
\begin{scope}[xshift=6.6cm]
\node[font=\small] at (2.85,3.15) {(b) which complex controls which scales};
\draw[->] (0,0.9) -- (5.7,0.9) node[right,font=\scriptsize] {$\eps$};
\foreach \x/\l in {0.4/{\eps_{k+2}},2.7/{\eps_{k+1}},5.0/{\eps_k}} {
  \draw (\x,0.82) -- (\x,0.98);
  \node[font=\scriptsize,anchor=north] at (\x,0.8) {$\l$};
}
\draw[decorate,decoration={brace,amplitude=4pt},c3!80!black] (0.42,1.1) -- (2.68,1.1) node[midway,above=5pt,font=\scriptsize,text=black] {$(\cV_{k+1},g_{k+1})$};
\draw[decorate,decoration={brace,amplitude=4pt},c1!80!black] (2.72,1.1) -- (4.98,1.1) node[midway,above=5pt,font=\scriptsize,text=black] {$(\cV_k,g_k)$};
\node[font=\scriptsize] at (2.85,2.15) {counted with the polytopes of};
\node[font=\scriptsize,align=center] at (2.85,-0.4) {$\norm{f-\tilde f_{k+1}}_\infty<\eps_{k+1}/4$, so for $\eps\ge\eps_{k+1}$\\ the values of $f$ are within $\eps/4$ of those of $\tilde f_{k+1}$};
\end{scope}
\end{tikzpicture}
\caption{The construction of \S\ref{sec:construction}. (a) A simplex of $K_k$ with its barycentric subdivision $K_k'$. By Lemma~\ref{lem:refine}, the point $h_k(\pi_{k+1}(y))$ lies in the closed simplex of $K_k'$ that carries $\pi_k(y)$ (shaded), so $\tilde f_{k+1}(y)$ is within $\delta_k/16$ of $f_k(y)$ and lies in the polytope $g_k(\sigma_{K_k}(\pi_k(y)))$ used to count the scales $[\eps_{k+1},\eps_k)$. (b) The scales $[\eps_{k+1},\eps_k)$ are counted with the polytopes of $(\cV_k,g_k)$. The later changes of the map are smaller than $\eps_{k+1}/4$, because the bound of Lemma~\ref{lem:poly} depends only on the number of vertices, so that $\eps_{k+1}$ is fixed before $g_{k+1}$ is chosen.}
\label{fig:upper}
\end{figure}
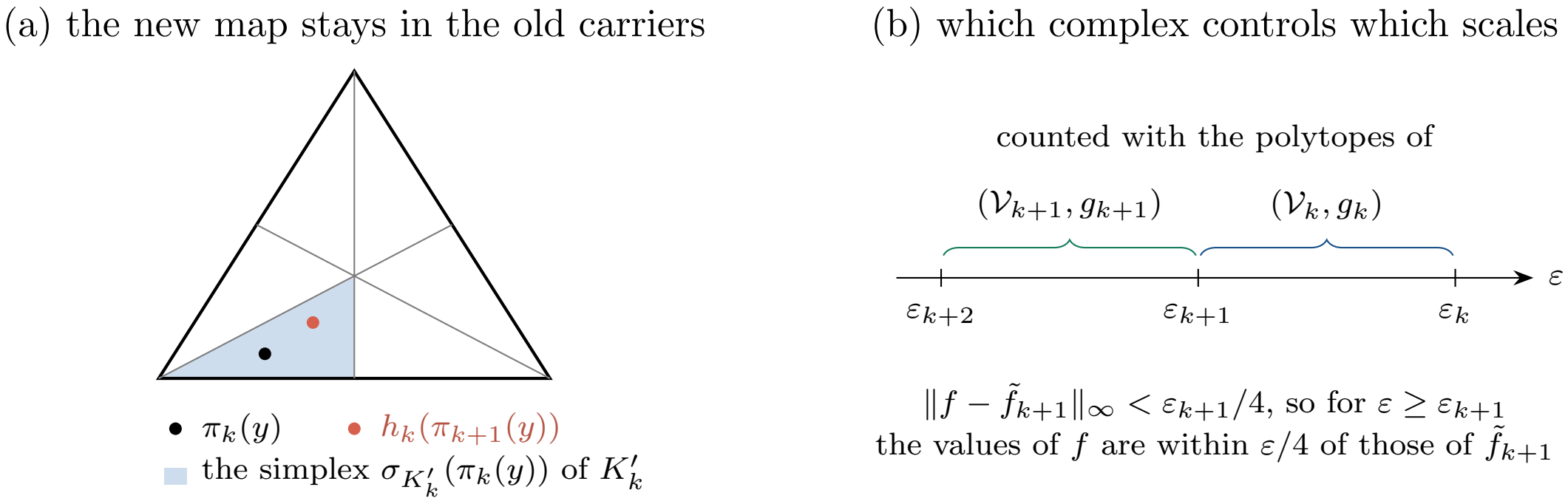

We show that the map $f$ of \S\ref{sec:construction} satisfies $\overline{\dim}_{\mathrm B}(X,P,d_f)\le\dim(X,P)$. By~(i), for every $\mu\in P$,
\begin{equation}\label{eq:closurek}
\int\ord(\cV_k,\cdot)\,d\mu\le\ord(\cV_k,P)<\dim(X,P)+\frac1k .
\end{equation}
Let $0<\eps<\eps_1$, and take $k$ with $\eps_{k+1}\le\eps<\eps_k$ (Figure~\ref{fig:upper}(b)). For a nonempty $\tau\subset\cV_k$ let $A_\tau$ be the set of points $x$ with $\{V\in\cV_k:\ x\in V\}=\tau$, and let $\xi$ consist of the nonempty sets $A_\tau$. This is a partition of $X$ with $|\xi|\le2^{|\cV_k|}$, and $\ord(\cV_k,x)=|\tau|-1$ for $x\in A_\tau$.

Let $A_\tau\ne\emptyset$, and let $\Delta_\tau:=\co\{e_V:\ V\in\tau\}$, a simplex of $K_k$. For $x\in A_\tau$, \eqref{eq:nerve} gives $\sigma_{K_k}(\pi_k(x))=\Delta_\tau$, so $\tilde f_{k+1}(x)\in g_k(\Delta_\tau)$ by~\eqref{eq:incl}, and $\norm{f(x)-\tilde f_{k+1}(x)}<\eps_{k+1}/4\le\eps/4$ by~\eqref{eq:closef}. So every point of $f(A_\tau)$ lies within distance less than $\eps/4$ of $g_k(\Delta_\tau)$, which is the convex hull of $|\tau|$ points of the unit ball of $\Ban$. Since $\eps/2<1$, Lemma~\ref{lem:poly} covers $g_k(\Delta_\tau)$ by at most $C(\eps/2)^{-(|\tau|-1)}$ open balls of radius $\eps/6$, where $C:=C_{|\cV_k|-1}$. The open balls with the same centres and radius $5\eps/12$ cover $f(A_\tau)$ and have diameter less than $\eps$. Their preimages under $f$ cover $A_\tau$ and have $d_f$-diameter less than $\eps$. Making them disjoint inside each $A_\tau$, we obtain a $(d_f,\eps)$-fine partition $\zeta$ that refines $\xi$ and has at most $C(2/\eps)^{|\tau|-1}$ members inside $A_\tau$. For $\mu\in P$, the conditional entropy $H_\mu(\zeta|\xi)$ is an average, with the weights $\mu(A_\tau)$, of entropies of partitions of the sets $A_\tau$ into at most $C(2/\eps)^{|\tau|-1}$ members. Since $\ord(\cV_k,x)=|\tau|-1$ for $x\in A_\tau$, it follows that
\[
H_\mu(\zeta)=H_\mu(\xi)+H_\mu(\zeta\,|\,\xi)\le\log|\xi|+\log C+\log\frac2\eps\int\ord(\cV_k,\cdot)\,d\mu .
\]
Since $\mathcal C(X,P,d_f,\eps)\le\sup_\mu H_\mu(\zeta)$ and $\log|\xi|\le|\cV_k|$, \eqref{eq:closurek} and the choice $\eps_k\le\eps(\cV_k,1/k)$ in~(iii), which means $2^{|\cV_k|}C\le\eps_k^{-1/k}\le\eps^{-1/k}$, give
\[
\mathcal C(X,P,d_f,\eps)\le\log\bigl(2^{|\cV_k|}C\bigr)+\Bigl(\dim(X,P)+\frac1k\Bigr)\log\frac2\eps\le\frac1k\log\frac1\eps+\Bigl(\dim(X,P)+\frac1k\Bigr)\log\frac2\eps .
\]
As $\eps\to0$ we have $k\to\infty$, so $\overline{\dim}_{\mathrm B}(X,P,d_f)\le\dim(X,P)$. Since $f$ is injective and $\norm{f-f^0}_\infty<\kappa$, this proves Theorem~\ref{thm:real}(b).\hfill$\square$

\subsection{Proof of Theorem~\ref{thm:real}(c)}\label{sec:proofBb}
If $\dim(X,P)=\infty$, the assertion follows from Lemma~\ref{lem:inj}(d). So assume $\dim(X,P)<\infty$. The following sets are adapted from the proof of~\cite[Theorem~4.7]{L}. If $f\in C(X,\Ban)$ is not injective, then $d_f$ is only a pseudometric, but $(d_f,\eps)$-fine partitions and $\mathcal C(X,P,d_f,\eps)$ are defined in the same way as for compatible metrics. For $0<\eps<1$ and $\eta>0$ let $\mathcal O(\eps,\eta)$ be the set of $f\in C(X,\Ban)$ such that
\[
\mathcal C(X,P,d_f,\eps_0)<\bigl(\dim(X,P)+\eta\bigr)\log\frac1{\eps_0}\qquad\text{for some }\eps_0\in(0,\eps).
\]
By Theorem~\ref{thm:real}(b), $\mathcal O(\eps,\eta)$ is dense. It is also open. Indeed, let $f\in\mathcal O(\eps,\eta)$, with $\eps_0$ as above, and choose a $(d_f,\eps_0)$-fine partition $\zeta$ with $\sup_{\mu\in P}H_\mu(\zeta)<(\dim(X,P)+\eta)\log(1/\eps_0)$. Let $s<\eps_0$ be the largest $d_f$-diameter of its members. If $\norm{g-f}_\infty<(\eps_0-s)/2$, then $|d_g(x,y)-d_f(x,y)|\le2\norm{g-f}_\infty$, so $\zeta$ is $(d_g,\eps_0)$-fine. Since $H_\mu(\zeta)$ does not depend on the metric, $g\in\mathcal O(\eps,\eta)$. By Lemma~\ref{lem:inj}(d) and the Baire category theorem in the Banach space $C(X,\Ban)$,
\[
\bigcap_{k\ge2}\ \bigcap_{r\ge1}\mathcal O(1/k,1/r)\ \cap\ \bigcap_{k\ge1}\cE_{1/k}
\]
is a dense $G_\delta$ subset of $C(X,\Ban)$. Its members are injective. For a member $f$ and every $r\ge1$ there are arbitrarily small $\eps_0$ with $\mathcal C(X,P,d_f,\eps_0)<(\dim(X,P)+1/r)\log(1/\eps_0)$, so $\underline{\dim}_{\mathrm B}(X,P,d_f)\le\dim(X,P)$.\hfill$\square$

\begin{remark}\label{rem:liminf}
Membership in $\mathcal O(\eps,\eta)$ is a condition at a single scale $\eps_0$, and this is what makes $\mathcal O(\eps,\eta)$ open. Accordingly, the Baire argument only produces arbitrarily small good scales, that is, a bound for the lower dimension. The map $f$ of \S\ref{sec:construction} satisfies the bound at all small scales, but the openness argument does not show that this property survives small perturbations. This is why Theorem~\ref{thm:real}(b) requires a construction that controls all scales at once.
\end{remark}

%=====================================================================
\section{Double variational principle for mean dimension}\label{sec:mmdproofs}

\subsection{Metric mean dimension}
The following comparison was used in~\S\ref{sec:intrommd}.

\begin{proposition}\label{prop:dom}
For every $\Z$-action $(X,T)$ and every compatible metric $d$ on $X$,
\[
\lmdimM(X,T,d)\le\underline{\dim}_{\mathrm B}(X,T,d)\qquad\text{and}\qquad\umdimM(X,T,d)\le\overline{\dim}_{\mathrm B}(X,T,d).
\]
\end{proposition}

Proposition~\ref{prop:dom} follows from the variational principle of Gutman and \'Spiewak~\cite[Theorem~3.1]{GS}: for every compatible metric $d$ on $X$,
\begin{equation*}
\begin{gathered}
\lmdimM(X,T,d)=\liminf_{\eps\to0}\frac{\sup_{\mu\in\Prob(X,T)}\inf_{\mesh(\xi,d)\le\eps}h_\mu(T,\xi)}{\log(1/\eps)},\\
\umdimM(X,T,d)=\limsup_{\eps\to0}\frac{\sup_{\mu\in\Prob(X,T)}\inf_{\mesh(\xi,d)\le\eps}h_\mu(T,\xi)}{\log(1/\eps)},
\end{gathered}
\end{equation*}%
where $h_\mu(T,\xi)$ is the entropy rate of $T$ with respect to $\mu$ and $\xi$~\cite{W}.

\begin{proof}[Proof of Proposition~\ref{prop:dom}]
Every $(d,\eps)$-fine partition $\xi$ is admissible in the infimum over $\mesh(\xi,d)\le\eps$, and $h_\mu(T,\xi)\le H_\mu(\xi)$~\cite[Theorem~4.12]{W}. Hence
\[
\sup_{\mu\in\Prob(X,T)}\inf_{\mesh(\xi,d)\le\eps}h_\mu(T,\xi)\le\sup_{\mu\in\Prob(X,T)}H_\mu(d,\eps)\le\mathcal C(X,T,d,\eps).
\]
Dividing by $\log(1/\eps)$ and taking lower and upper limits proves the proposition.
\end{proof}

The two sides of Proposition~\ref{prop:dom} differ as the Kolmogorov--Sinai entropy $h_\mu(T,\xi)$ differs from the Shannon entropy $H_\mu(\xi)$: the first is the cost per unit of time of naming the members of $\xi$ visited by an orbit, and the second is the cost of naming the member of $\xi$ that contains a single point (\S\ref{sec:introdvp}).

\subsection{Rate distortion dimensions}\label{sec:rdim}
Recall from~\cite[\S2.3]{LT} that, for a compatible metric $d$, $\mu\in\Prob(X,T)$ and $\eps>0$, the rate distortion function $R(d,\mu,\eps)$ is the infimum of $I(Z;Y)/N$, where $I$ denotes mutual information, over all $N\ge1$ and all random variables $Z$ and $Y=(Y_0,\dots,Y_{N-1})$ with values in $X$ such that $Z$ has distribution $\mu$ and
\[
\mathbb E\Bigl(\frac1N\sum_{n=0}^{N-1}d(T^nZ,Y_n)\Bigr)<\eps .
\]
The rate distortion dimensions $\lrdim(X,T,d,\mu)$ and $\urdim(X,T,d,\mu)$ are the lower and upper limits of $R(d,\mu,\eps)/\log(1/\eps)$ as $\eps\to0$~\cite[(1.2)]{LT}.

\begin{lemma}\label{lem:rdimR}
Let $d$ be a compatible metric on $X$ and $\mu\in\Prob(X,T)$. Then
\[
\lrdim(X,T,d,\mu)\le\underline{\dim}_{\mathrm R}(X,d,\mu)\qquad\text{and}\qquad\urdim(X,T,d,\mu)\le\overline{\dim}_{\mathrm R}(X,d,\mu).
\]
\end{lemma}

\begin{proof}
Let $\eps>0$ and let $\zeta$ be a $(d,\eps)$-fine partition of $X$. Choose $y_B\in B$ for $B\in\zeta$, let $Z$ be a random variable with distribution $\mu$, and take $N:=1$ and $Y_0:=y_{\zeta(Z)}$. Then $d(Z,Y_0)\le\max_{B\in\zeta}\diam_dB<\eps$. Since $Y_0$ is a function of $\zeta(Z)$, we have $I(Z;Y_0)\le H(Y_0)\le H_\mu(\zeta)$. Hence $R(d,\mu,\eps)\le H_\mu(\zeta)$, and taking the infimum over $\zeta$ and then lower and upper limits proves the lemma.
\end{proof}

\subsection{Proof of Corollary~\ref{cor:dvp}}
\begin{proof}[Proof of Corollary~\ref{cor:dvp}]
Let $d$ be a compatible metric on $X$. By~\cite[Corollary~3.13]{LT}, $\mdim(X,T)\le\sup_\mu\lrdim(X,T,d,\mu)$, and by Lemma~\ref{lem:rdimR} and the inequalities $\lrdim\le\urdim$ and $\underline{\dim}_{\mathrm R}\le\overline{\dim}_{\mathrm R}$, the four suprema in Corollary~\ref{cor:dvp} lie between $\sup_\mu\lrdim(X,T,d,\mu)$ and $\sup_\mu\overline{\dim}_{\mathrm R}(X,d,\mu)$. So they are at least $\mdim(X,T)$. Now suppose that $\overline{\dim}_{\mathrm B}(X,T,d)\le\dim(X,T)$, as for $d=d_f$ with $f$ as in Theorem~\ref{thm:real}(b). By~\eqref{eq:infobound} and the hypothesis,
\[
\sup_\mu\overline{\dim}_{\mathrm R}(X,d,\mu)\le\overline{\dim}_{\mathrm B}(X,T,d)\le\dim(X,T)=\mdim(X,T),
\]
so all four suprema are equal to $\mdim(X,T)$ for this $d$. Finally, \eqref{eq:LW} and Proposition~\ref{prop:dom} give $\mdim(X,T)\le\lmdimM(X,T,d)\le\umdimM(X,T,d)\le\overline{\dim}_{\mathrm B}(X,T,d)\le\dim(X,T)$, which is~\eqref{eq:mmdchain}.
\end{proof}

%=====================================================================
\appendix

\section{Full shifts and axiomatic obstructions}\label{sec:fullshift}
In this appendix we consider the full shift over $[0,1]^k$. We show that its dynamical box dimensions with respect to the standard metric are infinite, and so are the information dimensions of its Bernoulli measure, although its dynamical dimension is $k$ (Proposition~\ref{prop:fullshift}). So the minimum over metrics in Theorem~\ref{thm:dvp} cannot be replaced by the standard metric. We then show that the same holds for every dimension with three natural properties of box dimension and every metric for which the shift is Lipschitz (Corollary~\ref{cor:axioms}).

Let $k\ge1$, let $|v|:=\max_i|v_i|$ for $v\in\R^k$, and let $X_k:=([0,1]^k)^\Z$ with the shift $\sigma$, $(\sigma x)_n:=x_{n+1}$, and the compatible metric
\[
D(x,y):=\sum_{n\in\Z}2^{-|n|}\,|x_n-y_n| .
\]
The mean dimension of $(X_k,\sigma)$ is $k$~\cite{LW}, and so is its dynamical dimension~\cite[Theorem~8.1]{Me}. By Theorem~\ref{thm:real}, the dynamical box dimensions of $(X_k,\sigma,d)$ are at least $k$ for every compatible metric $d$, with equality for some $d$. For the standard metric $D$ they are infinite:

\begin{proposition}\label{prop:fullshift}
Let $\lambda$ be Lebesgue measure on $[0,1]^k$ and $\mu:=\lambda^{\otimes\Z}$. For $0<\eps<1$,
\[
\mathcal C(X_k,\sigma,D,\eps)\ge H_\mu(D,\eps)\ge k\Bigl(\log\frac1\eps\Bigr)^2.
\]
In particular,
\[
\underline{\dim}_{\mathrm B}(X_k,\sigma,D)=\overline{\dim}_{\mathrm B}(X_k,\sigma,D)=\underline{\dim}_{\mathrm R}(X_k,D,\mu)=\overline{\dim}_{\mathrm R}(X_k,D,\mu)=\infty.
\]
\end{proposition}

\begin{proof}
The first inequality holds since $\mu$ is $\sigma$-invariant. Put $L:=\log(1/\eps)$, and write $L=\ell+\vartheta$ with $\ell\in\Z$ and $0\le\vartheta<1$. Then
\[
\sum_{|n|\le\ell}(L-|n|)=(2\ell+1)L-\ell(\ell+1)=L^2+\vartheta(1-\vartheta)\ge L^2 .
\]
Let $E\subset X_k$ be a Borel set of $D$-diameter less than $\eps$. Since $|x_n-y_n|\le2^{|n|}D(x,y)$, the closure $E_n$ of $\{x_n:\ x\in E\}$ has diameter at most $2^{|n|}\eps$, so $\lambda(E_n)\le(2^{|n|}\eps)^k$ for $|n|\le\ell$. As $E\subset\prod_nE_n$,
\[
\mu(E)\le\prod_{|n|\le\ell}\bigl(2^{|n|}\eps\bigr)^k=2^{-k\sum_{|n|\le\ell}(L-|n|)}\le2^{-kL^2}.
\]
So every member of a $(D,\eps)$-fine partition $\zeta$ has $\mu$-measure at most $2^{-kL^2}$, and $H_\mu(\zeta)\ge kL^2$.
\end{proof}

The infinite value is not special to Definition~\ref{def:boxdim} or to the metric $D$: we now show that every dimension with three natural properties of box dimension is infinite for $(X_k,\sigma,d)$ whenever $\sigma$ is Lipschitz with respect to $d$.

Let $\dim_{\mathrm B}$ denote either the lower or the upper box dimension, with the same choice throughout. Suppose that a value $\mathfrak D(X,P,d)\in[0,\infty]$ is assigned to every TMP $(X,P)$ with $P\ne\emptyset$ and every compatible metric $d$ on $X$, and write $\mathfrak D(X,T,d):=\mathfrak D(X,\Prob(X,T),d)$ for a homeomorphism $T$ of $X$. Consider the following properties.
\begin{enumerate}[label=\textup{(\roman*)}]
\item\label{ax:box} \emph{Agreement with box dimension:} $\mathfrak D(X,\Prob(X),d)=\dim_{\mathrm B}(X,d)$.
\item\label{ax:sub} \emph{Monotonicity under subsystems:} if $T$ is a homeomorphism of $X$ and $K\subset X$ is a nonempty closed set with $T(K)=K$, then $\mathfrak D(K,T|_K,d|_{K\times K})\le\mathfrak D(X,T,d)$.
\item\label{ax:lip} \emph{Monotonicity under Lipschitz images:} if $f$ is a Lipschitz map from $(X,d)$ onto a compact metric space $(Y,d')$, then $\mathfrak D(Y,f_*P,d')\le\mathfrak D(X,P,d)$, where $f_*P:=\{f_*\mu:\ \mu\in P\}$ is closed and convex. In particular, equality holds if $f$ is bi-Lipschitz.
\end{enumerate}
By Proposition~\ref{prop:periodic} below, these properties force $\mathfrak D(X,T,d)$ to be at least the box dimension of the set of periodic points of each period whenever $T$ is Lipschitz, and for the full shift these sets have unbounded dimension.

\begin{proposition}\label{prop:periodic}
Assume \ref{ax:box}--\ref{ax:lip}. Let $T$ be a homeomorphism of $X$ that is Lipschitz for $d$, and for $p\ge1$ let $K_p:=\{x\in X:\ T^px=x\}$. Then
\[
\mathfrak D(X,T,d)\ge\sup\bigl\{\dim_{\mathrm B}(K_p,d|_{K_p\times K_p}):\ p\ge1,\ K_p\ne\emptyset\bigr\},
\]
where the supremum of the empty set is $0$.
\end{proposition}

\begin{proof}
Let $p\ge1$ with $K_p\ne\emptyset$. The set $K_p$ is closed and $T(K_p)=K_p$, so \ref{ax:sub} gives $\mathfrak D(X,T,d)\ge\mathfrak D(K_p,T|_{K_p},d|_{K_p\times K_p})$. Let $T$ be $L$-Lipschitz with $L\ge1$, and for $x,y\in K_p$ put
\[
d_p(x,y):=\max_{0\le j<p}d(T^jx,T^jy).
\]
Then $d\le d_p\le L^{p-1}d$ on $K_p$, and $T|_{K_p}$ is an isometry for $d_p$, since $T^p=\id$ on $K_p$. So the finite cyclic group $G$ generated by $T|_{K_p}$ acts on $K_p$ by isometries of $d_p$, and the $G$-invariant measures on $K_p$ are the $T|_{K_p}$-invariant ones. Let $q\colon K_p\to K_p/G$ be the quotient map, and equip $K_p/G$ with the metric $\rho([x],[y]):=\min_{g\in G}d_p(x,gy)$, which induces the quotient topology. Then $\rho(qx,qy)\le d_p(x,y)$, so $q$ is $1$-Lipschitz from $(K_p,d_p)$ onto $(K_p/G,\rho)$.

\emph{Comparing box dimensions.} Let $E\subset K_p/G$ be nonempty, put $r:=\diam_\rho E$, and choose $x\in q^{-1}(E)$. Then $q^{-1}(E)\subset\bigcup_{g\in G}\{y\in K_p:\ d_p(gx,y)\le r\}$, and each of these sets has $d_p$-diameter at most $2r$. Hence $N(K_p/G,\rho,\eps)\le N(K_p,d_p,\eps)\le|G|\,N(K_p/G,\rho,\eps/2)$, where the first inequality holds since $q$ is $1$-Lipschitz and onto. Since also $d\le d_p\le L^{p-1}d$, we obtain
\[
\dim_{\mathrm B}(K_p/G,\rho)=\dim_{\mathrm B}(K_p,d_p)=\dim_{\mathrm B}(K_p,d|_{K_p\times K_p}).
\]

\emph{Comparing invariant measures.} Let $\nu\in\Prob(K_p/G)$. For $\varphi\in C(K_p)$, the function $[x]\mapsto|G|^{-1}\sum_{g\in G}\varphi(gx)$ is well defined and continuous on $K_p/G$, and integrating it against $\nu$ defines a positive linear functional on $C(K_p)$ with value $1$ at the constant function $1$. By the Riesz representation theorem, this functional is integration against some $\mu\in\Prob(K_p)$. Then $\mu$ is $G$-invariant, and $q_*\mu=\nu$, since $\int\psi\circ q\,d\mu=\int\psi\,d\nu$ for $\psi\in C(K_p/G)$. Hence $q_*\Prob(K_p,T|_{K_p})=\Prob(K_p/G)$.

Applying~\ref{ax:lip} to the bi-Lipschitz identity map $(K_p,d|_{K_p\times K_p})\to(K_p,d_p)$ and to $q$, and then~\ref{ax:box} and the comparison of box dimensions, we obtain
\begin{align*}
\mathfrak D(K_p,T|_{K_p},d|_{K_p\times K_p})&=\mathfrak D(K_p,T|_{K_p},d_p)\ge\mathfrak D(K_p/G,\Prob(K_p/G),\rho)\\
&=\dim_{\mathrm B}(K_p/G,\rho)=\dim_{\mathrm B}(K_p,d|_{K_p\times K_p}).\qedhere
\end{align*}
\end{proof}

\begin{corollary}\label{cor:axioms}
Assume \ref{ax:box}--\ref{ax:lip}. Then $\mathfrak D(X_k,\sigma,d)=\infty$ for every compatible metric $d$ on $X_k$ for which $\sigma$ is Lipschitz.
\end{corollary}

\begin{proof}
For $p\ge1$, the set of $p$-periodic points of $\sigma$ is homeomorphic to $([0,1]^k)^p$, so its covering dimension is $kp$~\cite{HW}. Since the lower box dimension is at least the covering dimension~\cite{PS}, Proposition~\ref{prop:periodic} gives $\mathfrak D(X_k,\sigma,d)\ge kp$ for every $p\ge1$.
\end{proof}

\begin{lemma}\label{lem:axioms}
The dynamical box dimensions satisfy \ref{ax:box}--\ref{ax:lip}, with the lower or the upper box dimension in~\ref{ax:box}, respectively.
\end{lemma}

\begin{proof}
Property~\ref{ax:box} follows from~\eqref{eq:Ninfsup}. For~\ref{ax:sub}, a $(d,\eps)$-fine partition $\zeta$ of $X$ induces the $(d|_{K\times K},\eps)$-fine partition $\{A\cap K:\ A\in\zeta,\ A\cap K\ne\emptyset\}$ of $K$, with the same entropy for measures carried by $K$, so $\mathcal C(K,T|_K,d|_{K\times K},\eps)\le\mathcal C(X,T,d,\eps)$. For~\ref{ax:lip}, let $f$ be $L$-Lipschitz, and carry out the proof of Lemma~\ref{lem:swap} for $(Y,f_*P,d')$ at the scale $L\eps$. In Step~1, take a $(d,\eps)$-fine partition $\zeta$ of $X$ instead of a partition of $Y$, and choose $y_B\in f(B)$ for $B\in\zeta$. Since $f(B)$ has $d'$-diameter less than $L\eps$, the argument gives $F(f_*\mu,q)\le H_\mu(\zeta)+\log(1/(1-t))$ for $\mu\in P$, and Steps~2--4 give
\[
\mathcal C(Y,f_*P,d',9L\eps)\le\sup_{\mu\in P}H_\mu(d,\eps)\le\mathcal C(X,P,d,\eps),
\]
which gives~\ref{ax:lip}, since $\log(1/(9L\eps))/\log(1/\eps)\to1$ as $\eps\to0$.
\end{proof}

By Corollary~\ref{cor:axioms} and Lemma~\ref{lem:axioms}, the dynamical box dimensions of $(X_k,\sigma,d)$ are infinite for every compatible metric $d$ for which $\sigma$ is Lipschitz. In particular, $\sigma$ is not Lipschitz for the metrics $d_f$ in Theorem~\ref{thm:real}(b) and~(c).

\section{An equivalent formulation for dynamical box dimension}\label{sec:swapproof}
In Definition~\ref{def:boxdim} a single partition must serve all measures in $P$. In this appendix we show that this costs only a constant factor in the scale, that is, the partition can be chosen after the measure (Lemma~\ref{lem:swap}), which gives the formulas~\eqref{eq:swap} for the dynamical box dimensions. We also show that Definition~\ref{def:dim} has no such counterpart.

Throughout this appendix, $(X,P)$ is a TMP, $d$ is a compatible metric on $X$, and $B_d(x,r):=\{y:\ d(x,y)<r\}$.

\begin{lemma}[Choosing the partition after the measure]\label{lem:swap}
For every $\eps>0$,
\[
\mathcal C(X,P,d,9\eps)\le\sup_{\mu\in P}H_\mu(d,\eps)\le\mathcal C(X,P,d,\eps).
\]
In particular, \eqref{eq:swap} holds.
\end{lemma}

\begin{proof}
The second inequality holds because $H_\mu(d,\eps)\le H_\mu(\zeta)$ for every $\mu\in P$ and every $(d,\eps)$-fine partition $\zeta$. For the first one we may assume that $P\ne\emptyset$. We reduce the problem to a minimax problem on two compact convex subsets of Euclidean spaces, apply Sion's minimax theorem~\cite[Theorem~3.4]{Si} there, and then return to partitions. Fix $\eps>0$ and $0<t<1$.

\emph{Step 1: a finite-dimensional model for partitions.} Choose $z_1,\dots,z_m\in X$ with $X=\bigcup_{j=1}^mB_d(z_j,\eps)$, put $U_j:=B_d(z_j,2\eps)$, and consider the compact convex set
\[
\Delta:=\Bigl\{p\in\R^m:\ \sum_{j=1}^mp_j=1,\ p_j\ge\frac tm\text{ for }j=1,\dots,m\Bigr\}.
\]
For $p\in\Delta$ and $x\in X$ put $a(p,x):=\sum_{j:\,x\in U_j}p_j$, and for $\mu\in P$ let
\[
F(\mu,p):=\int_X\log\frac1{a(p,x)}\,d\mu(x).
\]
Since the sets $U_j$ cover $X$, we have $t/m\le a(p,x)\le1$, so $F(\mu,\cdot)$ is finite and continuous on $\Delta$, and it attains its minimum. Let $\mu\in P$, and let $\zeta$ be a $(d,\eps)$-fine partition. For $B\in\zeta$ choose $y_B\in B$ and an index $j(B)$ with $d(y_B,z_{j(B)})<\eps$, so that $B\subset U_{j(B)}$, and put
\[
r_j:=\sum_{B\in\zeta:\ j(B)=j}\mu(B),\qquad q_j:=(1-t)r_j+\frac tm .
\]
Then $q\in\Delta$, and $a(q,x)\ge(1-t)\mu(B)$ for $x\in B\in\zeta$, so $F(\mu,q)\le H_\mu(\zeta)+\log(1/(1-t))$. Taking the infimum over $\zeta$ and then the supremum over $\mu$, we obtain
\begin{equation}\label{eq:B1}
\sup_{\mu\in P}\ \min_{p\in\Delta}F(\mu,p)\le\sup_{\mu\in P}H_\mu(d,\eps)+\log\frac1{1-t}.
\end{equation}

\emph{Step 2: a finite-dimensional model for measures.} For $x\in X$ let $I(x):=\{j:\ x\in U_j\}$, let $\mathcal I:=\{I(x):\ x\in X\}$, and for $I\in\mathcal I$ let $E_I:=\{x\in X:\ I(x)=I\}$. The sets $E_I$ form a finite Borel partition of $X$, the function $a(p,\cdot)$ is constant on each of them, and every $I\in\mathcal I$ is nonempty, since the sets $U_j$ cover $X$. For $\mu\in P$ put $v(\mu):=(\mu(E_I))_{I\in\mathcal I}$, and let $Q\subset\R^{\mathcal I}$ be the closure of $\{v(\mu):\ \mu\in P\}$. Since $P$ is convex and $v$ is affine, $Q$ is a compact convex set of probability vectors. For $v\in Q$ and $p\in\Delta$ let
\[
\Phi(v,p):=\sum_{I\in\mathcal I}v_I\log\frac1{\sum_{j\in I}p_j},
\]
so that $F(\mu,p)=\Phi(v(\mu),p)$. The function $\Phi$ is continuous, affine in $v$ and convex in $p$. Since $\Delta$ is compact, the function $v\mapsto\min_{p\in\Delta}\Phi(v,p)$ is continuous, and since $\{v(\mu):\ \mu\in P\}$ is dense in $Q$,
\begin{equation}\label{eq:B2}
\max_{v\in Q}\Phi(v,p)=\sup_{\mu\in P}F(\mu,p),\qquad
\max_{v\in Q}\ \min_{p\in\Delta}\Phi(v,p)=\sup_{\mu\in P}\ \min_{p\in\Delta}F(\mu,p).
\end{equation}

\emph{Step 3: the minimax theorem.} The sets $Q$ and $\Delta$ are nonempty, compact and convex, and $\Phi$ is continuous, affine in $v$ and convex in $p$. So Sion's minimax theorem~\cite[Theorem~3.4]{Si} gives
\[
\min_{p\in\Delta}\ \max_{v\in Q}\Phi(v,p)=\max_{v\in Q}\ \min_{p\in\Delta}\Phi(v,p).
\]
Let $p^*\in\Delta$ attain the minimum on the left. By~\eqref{eq:B2} and~\eqref{eq:B1},
\begin{equation}\label{eq:B3}
\sup_{\mu\in P}F(\mu,p^*)\le\sup_{\mu\in P}H_\mu(d,\eps)+\log\frac1{1-t}.
\end{equation}

\emph{Step 4: back to partitions.} Put $a(x):=a(p^*,x)$. This function takes only finitely many values, so it attains its maximum on every nonempty subset of $X$. Put $R_0:=X$. As long as $R_{i-1}\ne\emptyset$, choose $x_i\in R_{i-1}$ with $a(x_i)=\max_{R_{i-1}}a$, and put
\[
B_i:=R_{i-1}\cap B_d(x_i,4\eps),\qquad R_i:=R_{i-1}\setminus B_d(x_i,4\eps).
\]
Each $x_i$ lies in some $U_j$, and then $U_j\subset B_d(x_i,4\eps)$, so no later $x_{i'}$ lies in $U_j$. Hence the construction stops after at most $m$ steps, with $R_N=\emptyset$ for some $N$. The sets $B_1,\dots,B_N$ are nonempty, since $x_i\in B_i$, and they form a partition $\eta$ of $X$ into Borel sets of diameter at most $8\eps$, so $\eta$ is $(d,9\eps)$-fine. The points $x_i$ are pairwise at distance at least $4\eps$, so each $U_j$ contains at most one of them, and
\[
\sum_{i=1}^Na(x_i)=\sum_{j=1}^mp^*_j\,\#\{i:\ x_i\in U_j\}\le\sum_{j=1}^mp^*_j=1 .
\]
If $x\in B_i$, then $x\in R_{i-1}$, so $a(x)\le a(x_i)$. Let $\mu\in P$. Gibbs' inequality, which holds for the weights $a(x_i)$ since their sum is at most $1$, and~\eqref{eq:B3} give
\[
H_\mu(\eta)\le\sum_{i=1}^N\mu(B_i)\log\frac1{a(x_i)}\le\int_X\log\frac1{a(x)}\,d\mu(x)=F(\mu,p^*)\le\sup_{\nu\in P}H_\nu(d,\eps)+\log\frac1{1-t}.
\]
Hence $\mathcal C(X,P,d,9\eps)\le\sup_{\nu\in P}H_\nu(d,\eps)+\log(1/(1-t))$ for every $t\in(0,1)$, which proves the first inequality. Finally, \eqref{eq:swap} follows, since $\log(1/(9\eps))/\log(1/\eps)\to1$ as $\eps\to0$.
\end{proof}

Lemma~\ref{lem:swap} has no counterpart for Definition~\ref{def:dim}: if the cover is chosen after the measure, the analogue of Definition~\ref{def:dim} vanishes. Indeed, let $\mu\in\Prob(X)$ and let $\cU$ be a cover of $X$. By~\eqref{eq:manywalls} in Step~1 of~\S\ref{sec:proofCmain}, applied to $P=\{\mu\}$, we have $\dim(\cU,\{\mu\})\le\int_XG(r,x)\,d\mu(x)$ for every radius vector $r$. Since the spheres around a fixed point are pairwise disjoint, $r$ can be chosen so that all walls $S_i(r)$ have $\mu$-measure zero, and then the right-hand side vanishes. So $\inf_{\cV\succeq\cU}\int_X\ord(\cV,x)\,d\mu(x)=0$.

%=====================================================================


\begin{thebibliography}{GQT19}

\bibitem[DL25]{DL}
A.~Dranishnikov and M.~Levin, \emph{A free $\Z$-action by isometries on a compact metric space which is not embeddable into a cubical shift}, preprint (2025), arXiv:2508.14628.

\bibitem[EN25]{EN}
G.~A.~Elliott and Z.~Niu, \emph{On the small boundary property, $\mathcal Z$-absorption, and Bauer simplexes}, preprint (2025), arXiv:2406.09748.

\bibitem[Gro99]{G}
M.~Gromov, \emph{Topological invariants of dynamical systems and spaces of holomorphic maps.~I}, Math. Phys. Anal. Geom. \textbf{2} (1999), 323--415.

\bibitem[Gut17]{Gu}
Y.~Gutman, \emph{Embedding topological dynamical systems with periodic points in cubical shifts}, Ergodic Theory Dynam. Systems \textbf{37} (2017), 512--538.

\bibitem[GLT16]{GLT}
Y.~Gutman, E.~Lindenstrauss and M.~Tsukamoto, \emph{Mean dimension of $\Z^k$-actions}, Geom. Funct. Anal. \textbf{26} (2016), 778--817.

\bibitem[GQT19]{GQT}
Y.~Gutman, Y.~Qiao and M.~Tsukamoto, \emph{Application of signal analysis to the embedding problem of $\Z^k$-actions}, Geom. Funct. Anal. \textbf{29} (2019), 1440--1502.

\bibitem[G\'S21]{GS}
Y.~Gutman and A.~\'Spiewak, \emph{Around the variational principle for metric mean dimension}, Studia Math. \textbf{261} (2021), 345--360.

\bibitem[GT20]{GT}
Y.~Gutman and M.~Tsukamoto, \emph{Embedding minimal dynamical systems into Hilbert cubes}, Invent. Math. \textbf{221} (2020), 113--166.

\bibitem[How95]{Ho}
J.~D.~Howroyd, \emph{On dimension and on the existence of sets of finite positive Hausdorff measure}, Proc. London Math. Soc. (3) \textbf{70} (1995), 581--604.

\bibitem[HW41]{HW}
W.~Hurewicz and H.~Wallman, \emph{Dimension Theory}, Princeton Mathematical Series~4, Princeton University Press, 1941.

\bibitem[Lin99]{L}
E.~Lindenstrauss, \emph{Mean dimension, small entropy factors and an embedding theorem}, Publ. Math. Inst. Hautes \'Etudes Sci. \textbf{89} (1999), 227--262.

\bibitem[LT14]{LTe}
E.~Lindenstrauss and M.~Tsukamoto, \emph{Mean dimension and an embedding problem: an example}, Israel J. Math. \textbf{199} (2014), 573--584.

\bibitem[LT19]{LT}
E.~Lindenstrauss and M.~Tsukamoto, \emph{Double variational principle for mean dimension}, Geom. Funct. Anal. \textbf{29} (2019), 1048--1109.

\bibitem[LW00]{LW}
E.~Lindenstrauss and B.~Weiss, \emph{Mean topological dimension}, Israel J. Math. \textbf{115} (2000), 1--24.

\bibitem[Mey26]{Me}
T.~Meyerovitch, \emph{A new notion of dimension for dynamical systems and shift embeddability}, Geom. Funct. Anal. (2026), \href{https://doi.org/10.1007/s00039-026-00742-4}{doi:10.1007/s00039-026-00742-4}; arXiv:2601.13161.

\bibitem[Mun84]{Mu}
J.~R.~Munkres, \emph{Elements of Algebraic Topology}, Addison-Wesley, 1984.

\bibitem[PS32]{PS}
L.~Pontrjagin and L.~Schnirelmann, \emph{Sur une propri\'et\'e m\'etrique de la dimension}, Ann. of Math. (2) \textbf{33} (1932), 156--162.

\bibitem[R\'en59]{Re}
A.~R\'enyi, \emph{On the dimension and entropy of probability distributions}, Acta Math. Acad. Sci. Hungar. \textbf{10} (1959), 193--215.

\bibitem[Shi26a]{Sh}
R.~Shi, \emph{Dynamical dimension and shift embeddability without the marker property}, preprint (2026), arXiv:2607.27880.

\bibitem[Shi26b]{Sh2}
R.~Shi, \emph{A sharp embedding theorem for topological dynamical systems}, preprint (2026), arXiv:2609.05664.

\bibitem[Sio58]{Si}
M.~Sion, \emph{On general minimax theorems}, Pacific J. Math. \textbf{8} (1958), 171--176.

\bibitem[Szp37]{Sz}
E.~Szpilrajn, \emph{La dimension et la mesure}, Fund. Math. \textbf{28} (1937), 81--89.

\bibitem[Wal82]{W}
P.~Walters, \emph{An Introduction to Ergodic Theory}, Graduate Texts in Mathematics~79, Springer, 1982.

\end{thebibliography}
\end{document}